\documentclass[11pt,reqno]{amsart}
\usepackage[T1]{fontenc}
\usepackage[utf8]{inputenc}
\usepackage{lmodern}
\usepackage[a4paper,hmargin=30mm,vmargin=27mm]{geometry}
\usepackage{amsmath,amssymb,amsthm,mathtools,mathrsfs}
\usepackage{enumitem,microtype,xcolor}
\usepackage[colorlinks=true,linkcolor=blue!50!black,citecolor=blue!50!black,urlcolor=blue!50!black]{hyperref}
\newtheorem{theorem}{Theorem}[section]
\newtheorem{proposition}[theorem]{Proposition}
\newtheorem{lemma}[theorem]{Lemma}

\newtheorem{conjecture}{Conjecture}
\newtheorem{problem}{Problem}
\newtheorem{question}{Question}

\theoremstyle{definition}

\theoremstyle{remark}

\numberwithin{equation}{section}
\AtBeginDocument{%
  \begingroup
    \normalfont\normalsize
    \global\normalparindent=4\fontdimen2
  \endgroup
  \parindent=\normalparindent
  \listparindent=\normalparindent
}
\setlist{listparindent=\normalparindent}
\setlist[enumerate]{label=\textup{(\roman*)},leftmargin=2.1em}
\setlist[itemize]{leftmargin=1.8em}
\newcommand{\doi}[1]{\href{https://doi.org/#1}{doi:\nolinkurl{#1}}.}
\newcommand{\arx}[1]{\href{https://arxiv.org/abs/#1}{arXiv:\nolinkurl{#1}}}

\newcommand{\R}{\mathbb R}
\makeatletter
\@ifundefined{subjclassname@2020}
  {\@namedef{subjclassname@2020}{\textup{2020} Mathematics Subject Classification}}{}
\makeatother

\newcommand{\dd}{\,\mathrm d}
\newcommand{\Z}{\mathbb Z}
\newcommand{\U}{\mathcal U}
\newcommand{\HH}{\mathcal H}
\DeclareMathOperator{\Ric}{Ric}
\DeclareMathOperator{\tr}{tr}
\DeclareMathOperator{\im}{im}
\DeclareMathOperator{\diver}{div}
\DeclareMathOperator{\vol}{vol}

\hypersetup{pdftitle={The Lichnerowicz conjecture for closed harmonic manifolds},
  pdfauthor={Xueyuan Wan},
  pdfsubject={Local symmetry and volume growth of closed harmonic manifolds},
  pdfkeywords={Harmonic manifold, Lichnerowicz conjecture, Busemann function}}
\title[The Lichnerowicz conjecture for closed harmonic manifolds]
{The Lichnerowicz conjecture for closed harmonic manifolds}
\author{Xueyuan Wan}
\address{Xueyuan Wan: Mathematical Sciences Research Center, Chongqing University of Technology, Chongqing 400054, China}
\email{xwan@cqut.edu.cn}

\date{December 14, 2026}

\begin{document}
\begin{abstract}
In this paper, we prove that every closed harmonic manifold is locally symmetric. This resolves the Lichnerowicz conjecture for closed manifolds and gives an affirmative answer to Problem 84 in Yau's 1982 list. Our proof treats the case of an infinite fundamental group by studying geodesic spheres in the noncompact universal cover. If the cover is nonflat, we show that the area of a sphere of radius $r$ is asymptotic to $C e^{h r}$ as $r \rightarrow \infty$ for some $C, h>0$. Knieper's rigidity theorem then implies that the cover is a symmetric space of rank one.
\end{abstract}
\maketitle

\section{Introduction}\label{sec:intro}

A Riemannian manifold is said to be \emph{harmonic} if, for any
point of the manifold, all sufficiently small geodesic spheres
about this point have constant mean curvature. In 1944, Lichnerowicz
\cite[\S18, pp.~167--168]{Li44} stated that a harmonic manifold
of dimension four is locally symmetric. At the end of his paper
he asked to what extent the result holds in higher dimensions.
The following conjecture is usually called the \emph{Lichnerowicz
conjecture} \cite[\S1.1]{Kr10}.

\begin{conjecture}[General form of Lichnerowicz's 1944 question]
\label{conj:lichnerowicz}
Every harmonic manifold is locally symmetric.
\end{conjecture}

In 1992, Damek and Ricci \cite{DR92} gave counterexamples to
Conjecture~\ref{conj:lichnerowicz}. Their examples are complete
simply connected harmonic manifolds which are not locally symmetric.
What happens if the manifold is \emph{closed}, i.e., compact and
without boundary? Its universal cover may well be noncompact.
However, none of the nonsymmetric Damek--Ricci spaces admits a
compact quotient \cite[Corollary~1.3]{He06}. For closed manifolds
the question had already been raised by Yau in 1982.

\setcounter{problem}{83}
\begin{problem}[{Yau, 1982 \cite{Ya82}}]\label{prob:yau}
Prove that a compact harmonic manifold is symmetric.
\end{problem}

Here we understand the symmetry in Problem~\ref{prob:yau} in the
local sense. In fact, any closed hyperbolic surface is harmonic.
By a theorem of Bochner \cite{Bo46}, its isometry group is finite.
Hence the surface is not homogeneous, whereas on a connected
globally symmetric space any two points are interchanged by the
symmetry at the midpoint of a geodesic joining them.

If the fundamental group is finite, the universal cover is compact.
Local symmetry then follows from Szab\'o's classification of
compact simply connected harmonic manifolds~\cite{Sz90}.

In this paper we settle the case in which the fundamental group
is \emph{infinite}. Together with Szab\'o's theorem, this proves
the Lichnerowicz conjecture for closed manifolds and answers
Problem~\ref{prob:yau} affirmatively in the sense of local symmetry.

\begin{theorem}\label{thm:main}
Let $M$ be a connected closed Riemannian manifold. Suppose that, for
each $p\in M$, every sufficiently small geodesic sphere about $p$
has constant mean curvature. Then $M$ is locally symmetric.
Its Riemannian universal cover is isometric to Euclidean space or,
after a constant rescaling, to a simply connected symmetric space
of rank one.
\end{theorem}

Let $n=\dim M$ and let $X$ be the universal cover of $M$ with
the induced metric. Since the covering map is a local isometry,
$X$ is harmonic. If the fundamental group of $M$ is infinite,
the fiber over any point is an infinite closed discrete subset of
$X$. Hence $X$ is noncompact. Denote by $\Gamma$ the group of
deck transformations. We shall use the compactness of $M=X/\Gamma$
to estimate the volume growth of $X$. Throughout this paper
a compact quotient is understood to be a compact manifold obtained
by a free, properly discontinuous action by isometries.

Recall that $M$ is \emph{locally symmetric} if, for any $p\in M$,
the map $\exp_p u\mapsto\exp_p(-u)$ is an isometry near $p$.
This is equivalent to $\nabla R=0$, where $R$ denotes the curvature
tensor and $\nabla$ the Levi-Civita connection. For a complete
connected manifold $M$, local symmetry of $M$ is equivalent to
global symmetry of its universal cover $X$. The symmetries of
$X$ need not descend to global isometries of $M$.

In the notation of Lichnerowicz, $H_n$ denotes a Riemannian
space which is harmonic at every point \cite[\S3, p.~149]{Li44}.
On p.~167 he stated that $H_4$ is symmetric and indecomposable
(\emph{sym\'etrique ind\'ecomposable}). In view of
\cite[(5-4) and (5-5), p.~152]{Li44}, the identity just before the
statement means that the curvature tensor is parallel
($\nabla R=0$). A proof of the four-dimensional result was given
by Walker \cite[Theorem~1]{Wa49} in 1949. In dimension five,
Nikolayevsky \cite[Theorem~1]{Ni05} proved that a harmonic
manifold has constant sectional curvature.

For harmonic manifolds with additional geometric structure,
Connell and Shah \cite[Theorems~3.1 and~4.1]{CS26} obtained a
pointwise criterion for local symmetry. In the K\"ahler case
and in the quaternionic K\"ahler case of real dimension at least
eight, they derived a curvature inequality from the third Ledger
identity. Equality for a single unit tangent vector at one point
is equivalent to local symmetry.

By a theorem of Ledger \cite{Le57}, a symmetric space is harmonic
if and only if it is flat or of \emph{rank one}. In the latter
case every maximal totally geodesic flat has dimension one.
This explains the last assertion of Theorem~\ref{thm:main}.
In particular, a nonflat harmonic symmetric space is
indecomposable (see also \cite[\S16, p.~165]{Li44}). In fact,
in a Riemannian product of two factors of positive dimension,
the product of a geodesic in each factor gives a totally geodesic
flat surface.

In the compact simply connected case, Szab\'o used an isometric
embedding given by eigenfunctions, as studied by Besse
\cite[Theorem~6.99]{Be78}. For an intrinsic approach we refer
to Ranjan \cite{Ra00}.

The Damek--Ricci spaces are homogeneous, i.e., for any two points
$p$ and $q$ there exists an isometry of the space taking $p$ to
$q$. For local homogeneity one requires an isometry between
neighborhoods of $p$ and $q$ taking $p$ to $q$. Heber
\cite[Corollaries~1.2 and~1.3]{He06} classified the simply
connected homogeneous harmonic spaces. He also proved that a
complete locally homogeneous harmonic manifold of finite volume
is flat or locally symmetric of rank one.

For comparison, Martinez Wagner \cite[Theorem~A]{MW26} proved a
splitting theorem for connected Einstein manifolds of negative
Ricci curvature. If a connected Lie group acts properly by
isometries with compact orbit space, the manifold is isometric
to the product of a homogeneous manifold and a compact manifold.
In Theorem~\ref{thm:main} the group $\Gamma$ acting on $X$ with
compact quotient is discrete.

Let us recall the relation between the above definition of
harmonicity and the existence of radial harmonic functions
(see Ruse \cite{Ru31} and Copson and Ruse \cite{CR40}).
Assume that $n\geq2$. Take a normal ball about $p$ and denote
by $r$ the distance from $p$. We use the convention
$\Delta=\diver\nabla$. Since $|\nabla r|=1$ off the center,
for any smooth function $u(r)$ one has
\[
              \Delta u(r)=u''(r)+(\Delta r)u'(r).
\]
Here $\Delta r$ is the mean curvature of the geodesic sphere
of radius $r$ about $p$, i.e., the sum of the principal curvatures
with respect to the outward unit normal.

If $\Delta r$ depends only on $r$, then $\Delta u=0$ is an
ordinary differential equation for $u(r)$. Taking any $r_0$
in the interval of radii, we obtain a nonconstant solution by
prescribing $u'(r_0)=1$. Conversely, suppose that $u(r)$ is a
nonconstant harmonic function on the punctured ball. Along any
radial geodesic, $u'$ satisfies a homogeneous linear equation of
the first order. If $u'$ vanished at one point, it would vanish
along the whole segment and $u$ would be constant. Hence $u'$
never vanishes. From the above equality we get
$\Delta r=-u''/u'$, which depends only on $r$. Thus $\Delta r$
is constant on each geodesic sphere.

\subsection{The area of a geodesic sphere}
Suppose that $X$ is noncompact. For any fixed $p\in X$, let
$S_pX$ be the unit sphere in $T_pX$ and denote by $\sigma_p$ the
round measure on $S_pX$ normalized to have total mass one.
For $v\in S_pX$, set $\gamma_v(r)=\exp_p(rv)$. As we shall see
in Section~\ref{sec:polar}, the map $(r,v)\mapsto\gamma_v(r)$
gives global polar coordinates on $X\setminus\{p\}$. With respect
to these coordinates, the volume element is given by
\begin{equation}\label{eq:polar}
             \dd\vol_X=\omega_{n-1} f(r)\dd r\dd\sigma_p(v),
       \qquad \lim_{r\downarrow0} f(r)/r^{n-1}=1.
\end{equation}
Here $\omega_{n-1}$ denotes the area of the unit sphere in
$\R^n$. The function $f$ is independent of both $p$ and $v$.
The mean curvature $m(r)=f'(r)/f(r)$ is nonincreasing and has
a limit $h\geq0$ as $r\to\infty$. For $h=0$, it follows from
the results of Ranjan and Shah \cite{RS02} and Nikolayevsky
\cite{Ni05} that $X$ is flat.

Suppose now that $h>0$. By integration we get $\log f(r)=hr+o(r)$.
This estimate alone allows an extra factor $r$ in the area of a
geodesic sphere. One says that $X$ has \emph{purely exponential
volume growth} if there exist constants $0<c\leq C<\infty$ such that
\[
                  c e^{hr}\leq f(r)\leq C e^{hr}\qquad(r\geq1)
\]
(see \cite[Definition~2.2]{Kn12}). Since
$(\log f(r)-hr)'=m(r)-h\geq0$, the lower bound holds with
$c=f(1)e^{-h}$. Peyerimhoff asked whether $e^{-hr}f(r)$ is also
bounded from above \cite[p.~670]{Kn12}. The question appears in
the survey of Knieper and Peyerimhoff in the following form.

\begin{question}[{Knieper and Peyerimhoff, 2013 \cite[p.~3]{KP13}}]
\label{ques:growth}
Does every nonflat simply connected noncompact harmonic manifold
have purely exponential volume growth?
\end{question}

On the same page the authors pointed out that the question was
open even for manifolds admitting a compact quotient. We show
that the existence of such a quotient suffices. We impose no
condition on the rank of $X$ or on the sign of its sectional
curvature.

\begin{theorem}\label{thm:growth}
Let $X$ be a complete, simply connected, noncompact harmonic manifold
that admits a compact Riemannian quotient. If $h>0$, then
\begin{equation}\label{eq:limit}
                       0<\lim_{r\to\infty}e^{-hr}f(r)<\infty .
\end{equation}
\end{theorem}

Thus \emph{Theorem~\ref{thm:growth} answers
Question~\ref{ques:growth} affirmatively for manifolds admitting
a compact Riemannian quotient}. Indeed, if $X$ is nonflat, then
$h>0$ by Theorem~\ref{thm:zero} below. Since $e^{-hr}f(r)$ is
nondecreasing, its finite limit in \eqref{eq:limit} gives the
required upper bound. We can now apply the following result of
Knieper.

\begin{theorem}[{\cite[Corollaries~3.2 and~3.7]{Kn12}}]\label{thm:knieper}
If a complete, simply connected, noncompact harmonic manifold
has purely exponential volume growth and admits a compact quotient,
then it is a symmetric space of strictly negative sectional curvature.
\end{theorem}

Knieper proved that $X$ has purely exponential volume growth if
and only if it has rank one, and that in this case the geodesic
flow is uniformly hyperbolic \cite[Theorems~3.5 and~4.8]{Kn12}.
We shall recall the definition of rank in terms of Jacobi tensors
in Section~\ref{sec:analytic}.

Recall that at time $t$ the geodesic flow on the unit tangent
bundle $SX$ maps $v$ to $\dot\gamma_v(t)$. In the uniformly
hyperbolic case the tangent bundle of $SX$ is the direct sum of
the flow direction and two invariant subbundles. The differential
of the flow contracts one of them in positive time and the other
in negative time at a uniform exponential rate.

In the proof of his rigidity theorem \cite[Theorem~3.6]{Kn12},
Knieper combined the results of Foulon and Labourie \cite{FL92}
and Benoist, Foulon and Labourie \cite{BFL92} on the geodesic
flow with the entropy results of Freire and Ma\~n\'e \cite{FM82}
and Besson, Courtois and Gallot \cite{BCG95}.

For manifolds of negative sectional curvature the rigidity
result was known earlier. When the universal cover is noncompact
and nonflat, Knieper also obtained rigidity if the fundamental
group is Gromov hyperbolic or if the manifold has no focal points
\cite[Theorems~4.9 and~6.5]{Kn12}. In the latter case he first
proved that the cover has rank one. See also the account of
these cases in Csik\'os and Horv\'ath \cite[p.~252]{CH26}.
Since the quotient is compact,
Gromov hyperbolicity of the group is equivalent to the existence
of a constant such that each side of any geodesic triangle in $X$
lies within this distance of the other two sides taken together.
The condition of no focal points means that for any nonzero Jacobi
field $J$ with $J(0)=0$, one has $(|J|^2)'(t)>0$ for all $t>0$.

A manifold without conjugate points is said to be
\emph{asymptotically harmonic} if all the horospheres of its
universal cover have the same constant mean curvature. Here the
horospheres are the level sets of the Busemann functions defined
in \eqref{eq:busemann}. For closed asymptotically harmonic
manifolds, Zimmer \cite[Theorem~1]{Zi12} proved rigidity under
several alternative assumptions, one of which is purely exponential
growth of the volumes of balls. For asymptotically harmonic
manifolds with bounded curvature tensor and bounded first
covariant derivative of the curvature tensor, Knieper and
Peyerimhoff \cite[Theorem~1.5]{KP15} proved that rank one is
equivalent to purely exponential volume growth.

The growth condition in Question~\ref{ques:growth} also occurs
in harmonic analysis. Biswas, Knieper and Peyerimhoff \cite{BKP21}
developed the Fourier transform on harmonic manifolds under this
assumption. With the additional hypothesis of nonpositive
sectional curvature, Dewan \cite{De26} studied the boundary
behaviour of eigenfunctions and superharmonic functions.

Knieper, Park and Peyerimhoff
\cite[Definition~1 and Corollary~6]{KPP25} proved that a closed
rank one manifold without conjugate points is locally symmetric
if the horospherical mean curvature is continuous on the unit
tangent bundle, is invariant under the geodesic flow and takes
the same value on opposite vectors. The bounds on the curvature
tensor and its covariant derivative in their result follow here
from compactness. For the nonflat cover $X$ considered here,
rank one follows from Theorem~\ref{thm:growth} and
\cite[Corollary~3.2]{Kn12}. To prove Theorem~\ref{thm:growth},
we use the mean curvature of geodesic spheres at finite radii.

\subsection{The idea of the proof}
For any $x\ne p$, denote by $\pi_p(x)$ the initial unit tangent
vector of the geodesic segment joining $p$ to $x$. Considering
$\pi_p$ as a function with values in $T_pX$ and using the
eigenfunction equation of Ranjan and Shah \cite[\S4]{RS02},
we obtain
\[
                |d_x\pi_p|^2=-m'(r),\qquad r=d(p,x),
\]
where $|d_x\pi_p|^2=\sum_i |d_x\pi_p(e_i)|^2$ for any orthonormal
basis $(e_i)$ of $T_xX$. Since $m$ decreases to $h$, by integrating
along any ray $\gamma_v$ issuing from $p$ we get
\[
                \int_1^\infty |d_{\gamma_v(r)}\pi_p|^2\dd r=m(1)-h.
\]
We shall prove the finiteness of the \emph{first moment}
\begin{equation}\label{eq:first}
                    \int_1^\infty r\,|d_{\gamma_v(r)}\pi_p|^2\dd r.
\end{equation}
In fact, by \eqref{eq:moment} below, the finiteness of this
integral is equivalent to the boundedness of $f(r)e^{-hr}$.

Take another point $q$. As $r$ tends to infinity,
$\pi_q(\gamma_v(r))$ tends to a unit vector $F_{pq}(v)$ at $q$.
It is known that $F_{pq}$ is a homeomorphism. In order to
differentiate this map, we first find a point $p$ and a nonempty
open set of directions at this point on which $F_{pq}$ is real
analytic for \emph{every} $q$. The open set must be the same for
$q$ near $p$ and for points arbitrarily far away. We use the
determinant of a Jacobi tensor to prove the local assertion.
To prove the analytic dependence on $v$ at an arbitrary point,
we expand the Busemann functions in a Fourier series in the
angular variables. Each coefficient of nonzero frequency is
harmonic in the space variable.

Suppose that the integral in \eqref{eq:first} is infinite. For
any $v$ in the above open set, we integrate the positive
endomorphisms $d\pi_p\,d\pi_p^*$ along $\gamma_v$ with weight
$\min\{r,T\}$ and divide by the trace of the integral. Here $*$
denotes the adjoint. As $T\to\infty$, the ratio of
the corresponding traces for two fixed centers tends to one,
provided that we integrate along the same ray outside a fixed
ball containing both centers.
By comparing the two angular maps in Section~\ref{sec:energy},
we get a positive semidefinite endomorphism $H$ of trace one
on $T_v S_pX$ such that
\[
                  \tr\bigl(D_vF_{pq}\,H\,D_vF_{pq}^*\bigr)=1
                  \qquad(q\in X).
\]
It is important here that the same $H$ can be taken for all $q$.
In fact, the restrictions of $D_vF_{pq}$ to the image of $H$
are then uniformly bounded. This image may be a proper subspace
of $T_v S_pX$. We shall see in Section~\ref{sec:horizontal} how
to find submanifolds of positive dimension on which nearby points
can be joined by short curves in the directions so obtained.

Each deck transformation gives a map of the unit sphere at $p$
by a change of center followed by a linear isometry. Applying
the above estimate to these maps and their inverses, we find a
direction $v_*$ with the following property. The mean of the
squared Euclidean distances of the image vectors from $v_*$
has a positive lower bound independent of the deck transformation.
In Section~\ref{sec:finish} we compute this mean by integrating
a harmonic function on $X$ over geodesic spheres. By the compactness
of the quotient we can then choose a sequence of deck transformations
for which the mean tends to zero. This contradiction proves the
finiteness of \eqref{eq:first}.

\section{Geodesic spheres and angular maps}\label{sec:polar}

\subsection{The common density}
Let us first recall how to obtain \eqref{eq:polar} from the local
definition of harmonicity. For the independence of the center and
the case of a noncompact universal cover, see \cite[\S3]{Li44},
\cite[\S1]{Sz90} and \cite[Lemma~2.7]{Zi14}. In dimensions zero
and one the complete simply connected cover is a point and the
real line, respectively. Hence we may assume that $n\geq2$.
In the case of Theorem~\ref{thm:growth}, we denote the given
compact quotient also by $M$.

Let $SX=\bigcup_{p\in X}S_pX$ be the unit tangent bundle of $X$.
Denote by $\langle\cdot,\cdot\rangle$, $|\cdot|$ and $\nabla$
the Riemannian metric, the corresponding norm and the Levi-Civita
connection, respectively. We also use $\nabla u$ to denote the
gradient of a function $u$. For any $v\in S_pX$, by parallel
translation along $\gamma_v$ we identify $\dot\gamma_v(t)^\perp$
with $v^\perp$. On $v^\perp$ let $A_v$ be the solution of the
Jacobi equation
\begin{equation}\label{eq:jacobi}
 A_v''+R_v A_v=0,\qquad A_v(0)=0,\quad A_v'(0)=I,
 \qquad R_v(t)u=R(u,\dot\gamma_v(t))\dot\gamma_v(t).
\end{equation}
Here $I$ denotes the identity on $v^\perp$ and the derivatives
are taken in a parallel frame. We take the sign of the curvature
tensor $R$ so that $R_v=I$ on the unit sphere with its round
metric. A vector field $J$ along the geodesic satisfying
$J''+R_vJ=0$ is called a Jacobi field. A matrix whose columns are
Jacobi fields is called a Jacobi tensor. In particular, the columns
of $A_v$ are obtained by varying the initial direction of
$\gamma_v$ with $p$ fixed.

For sufficiently small $r>0$, the volume density with respect to
$\dd r$ and the ordinary area measure of the unit sphere $S_pX$
is $\det A_v(r)$. The shape operator of the geodesic sphere of
radius $r$ about $p$ is given by $A_v'(r)A_v(r)^{-1}$ at
$\gamma_v(r)$. Taking the trace, we see that the mean curvature
is the logarithmic derivative of $\det A_v(r)$ with respect to
$r$. By the assumption of harmonicity, it is independent of $v$.
Thus for any $v,w\in S_pX$, the quotient
$\det A_v(r)/\det A_w(r)$ is constant for small $r>0$. Since
$A_v(r)=rI+O(r^3)$, the quotient tends to one as $r\to0^+$.
Hence the two determinants are equal.

By differentiating \eqref{eq:jacobi} at $r=0$, we get
\[
 A_v(r)=rI-\tfrac16r^3 R_v(0)-\tfrac1{12}r^4R_v'(0)+O(r^5).
\]
Taking the determinant and dividing by $r^{n-1}$, we obtain
\begin{equation}\label{eq:ledger}
 \frac{\det A_v(r)}{r^{n-1}}
 =1-\tfrac16\Ric(v,v)r^2-\tfrac1{12}(\nabla_v\Ric)(v,v)r^3
   +O(r^4),
\end{equation}
where $\Ric$ denotes the Ricci tensor of the metric $g$. Since
the coefficient of $r^2$ is independent of the unit vector, we
have $\Ric=\lambda g$ for some function $\lambda$. Comparing
the coefficients of $r^3$ for $v$ and $-v$, we get $d\lambda(v)=0$.
Thus the metric is Einstein with constant Einstein factor.

In dimension two we have constant Gaussian curvature, so the
local models of constant curvature give coordinates in which
$g$ is real analytic. In higher dimensions, $g$ is real analytic
in harmonic coordinates by the theorem of DeTurck and Kazdan
\cite[Theorem~5.2]{DK81}. Take any point in the intersection
of two such coordinate neighborhoods. By the geodesic equation
and the analytic inverse function theorem, the normal coordinates
at this point are analytic in both systems of coordinates. Hence
the change of coordinates is real analytic.

By completeness, $A_v(r)$ is defined for all $r$. The coefficients
of the Jacobi equation are real analytic along the geodesic, so
the signed determinant $\det A_v(r)$ is real analytic in $r$.
For fixed $p$, it is independent of $v\in S_pX$ for small $r>0$,
hence for all $r$. We denote the common value by $f_p(r)$.

Let us now compare the densities at the endpoints of a geodesic
segment of length $r$ joining $p$ to $q$. Take two normal Jacobi
fields $J$ and $K$ along this segment with $J(0)=0$, $J'(0)=u$,
$K(r)=0$ and $K'(r)=-w$. From the Jacobi equation we see that
$\langle J',K\rangle-\langle J,K'\rangle$ is constant along
the segment. In particular,
$\langle u,K(0)\rangle=\langle J(r),w\rangle$.
Since the two normal vectors at the endpoints are arbitrary,
the Jacobi matrix for the reversed segment is the transpose of
the one for the original segment in the corresponding parallel
frames. Taking determinants, we get $f_p(r)=f_q(r)$.

By compactness of $M$, its injectivity radius $\operatorname{inj}(M)$
is positive. Lifting normal balls to the cover, we see that the
injectivity radius of the cover is at least $\operatorname{inj}(M)$.
Fix $0<r<\tfrac13\operatorname{inj}(M)$. For $0<d(p,p')<r$, extend
the minimizing segment from $p$ to $p'$ in both directions up to
the sphere of radius $r$ about $p$. The two segments from $p'$
to the sphere have lengths $r-d(p,p')$ and $r+d(p,p')$. Both
lengths are less than $2r$, so both segments are minimizing.
Since the sphere is connected, the distance from $p'$ to a point
on the sphere must take the value $r$ at some point $q$. Thus
$d(p,q)=d(p',q)=r$. Applying the above equality to the two
segments ending at this point, we get $f_p(r)=f_q(r)=f_{p'}(r)$.

For any such $r$, the function $p\mapsto f_p(r)$ is locally
constant, hence constant by connectedness. By analytic continuation
we obtain a common function $f$ for all centers and all times.
Reversing the initial direction, we have in parallel frames
$A_{-v}(r)=-A_v(-r)$. It follows that $f(-r)=(-1)^{n-1}f(r)$
and that $f(r)/r^{n-1}$ extends to an even analytic function
at the origin.

For compact $X$, we have the following theorem of Szab\'o.

\begin{theorem}[{\cite{Sz90}}]\label{thm:szabo}
Every compact simply connected harmonic manifold of positive
dimension is a symmetric space of rank one.
\end{theorem}

In the following we assume that $X$ is noncompact. For any
$p\in X$, take a sequence $(q_j)$ leaving every compact subset
of $X$. By completeness there is a minimizing segment from $p$
to each $q_j$. Passing to a subsequence, we may assume that the
initial unit vectors converge. The corresponding segments converge
on compact time intervals to a minimizing ray. No interior point
of a minimizing segment is conjugate to its initial point, i.e.,
no nonzero Jacobi field vanishes at both points. Applying this to
arbitrarily long segments of the ray, we see that $f$ has no
positive zero. Since the density is independent of the direction
and the center, $\exp_p$ is a local diffeomorphism for every
$p\in X$.

By the Gauss lemma, the length of any curve in the pullback
metric on $T_pX$ is at least the absolute value of the change
in the radial coordinate. Hence any Cauchy sequence for this
metric lies in a closed Euclidean ball. Such a ball is compact
also in the topology of the pullback metric, so the metric is
complete. Thus $\exp_p$, being a local isometry from a complete
connected manifold, is a covering map. Since $X$ is simply
connected, it is a diffeomorphism. In particular, any two points
of $X$ can be joined by only one geodesic segment. By completeness
there is a minimizing segment, so every geodesic segment in $X$
is minimizing. We have thus proved \eqref{eq:polar}. Moreover,
$\Delta_x d(p,x)=m(d(p,x))$ for $x\ne p$.

\subsection{The energy of a direction}
For any $x\ne p$, set $r_p(x)=d(p,x)$, $N_p(x)=\nabla_x r_p$
and $\pi_p(x)=-\nabla_p d(p,x)$. By the first variation formula,
$\pi_p(\gamma_v(r))=v$ and $N_p(\gamma_v(r))=\dot\gamma_v(r)$.
For a map with values in a fixed Euclidean space, we take the
Laplacian of each component. Denote by $L$ a linear map between
two inner product spaces and by $L^*$ its adjoint. For the
Hilbert--Schmidt norm of $L$ we have $|L|^2=\tr(LL^*)$.

The first equality in the following lemma is the eigenfunction
equation of Ranjan and Shah for the components of $\pi_p$
\cite[\S4]{RS02}, written in vector form.

\begin{lemma}[{\cite[\S4]{RS02}, \cite[Proposition~7.1 and (7.2)]{KP13}}]
\label{lem:angular}
At $x=\gamma_v(r)$ with $r>0$, we have
\begin{equation}\label{eq:angular}
 \Delta\pi_p=m'(r)\pi_p,\qquad
 |d_x\pi_p|^2=\tr\bigl((A_v(r)^*A_v(r))^{-1}\bigr)=-m'(r).
\end{equation}
\end{lemma}
\begin{proof}
For any $u\in T_pX$, differentiate $\Delta_x d(p,x)=m(d(p,x))$
with respect to $p$ in the direction $u$. The derivative of
$d(p,x)$ is $-\langle\pi_p(x),u\rangle$. Since the Laplacian
in the variable $x$ is independent of $p$, we get
\[
  \Delta_x\langle\pi_p(x),u\rangle
    =m'(d(p,x))\langle\pi_p(x),u\rangle.
\]
As $u$ is arbitrary, this proves the first equality. On the other
hand, by $|\pi_p|^2=1$ one has
\[
  0=\tfrac12\Delta|\pi_p|^2
     =\langle\Delta\pi_p,\pi_p\rangle+|d\pi_p|^2.
\]
From $\pi_p(\exp_p(rv))=v$, we see that $\pi_p$ is constant
along the ray, i.e., $d_x\pi_p$ vanishes on $N_p$. Differentiating
the same equality with respect to $v$, we obtain
$d_x\pi_p=A_v(r)^{-1}$ on $N_p^\perp$. Taking the squared
Hilbert--Schmidt norm gives the remaining equalities.
\end{proof}

Set $a(r)=-m'(r)$. By the above lemma, $a(r)>0$ and hence $m$
is strictly decreasing. If $m$ were negative at some radius,
we would have $m(r)\leq-c<0$ for all sufficiently large radii.
Integrating this inequality and using \eqref{eq:polar}, we see
that the total volume would be finite. On the other hand, along a
ray take balls of radius one with successive centers three units
apart. These balls are disjoint and have the same positive
volume. Hence $m$ is nonnegative and decreases to a limit
$h\geq0$. By integrating $a(t)=-m'(t)$ from $r$ to infinity,
we obtain
\begin{equation}\label{eq:e}
                    m(r)-h=\int_r^\infty a(t)\dd t .
\end{equation}

Note that $h$ is just the volume entropy
$\lim_{r\to\infty}r^{-1}\log\vol B(p,r)$, where $B(p,r)$ denotes
the open ball of radius $r$ about $p$. In fact, for any
$\varepsilon>0$ we have $h\leq m(t)\leq h+\varepsilon$ for
sufficiently large $t$. Since $m=(\log f)'$, we get lower and
upper exponential bounds for $f$ with the corresponding exponents.
Integrating $f$ over $[0,r]$ gives the upper bound for the ball
volume. For the lower bound it suffices to integrate over
$[r-1,r]$. Letting the upper exponent decrease to the lower
one gives the assertion.

By a theorem of Nikolayevsky, $f$ is a finite sum of terms
$P(r)e^{\lambda r}$, where $P$ is a polynomial and $\lambda$
is a complex number. For $h=0$, this implies that $f$ has at
most polynomial growth. Indeed, after combining terms with the
same exponent, suppose the largest real part of the exponents
were positive. Dividing by the corresponding real exponential
and by the highest power occurring among these terms, we would
obtain a nonzero trigonometric polynomial plus a term tending
to zero. By the above exponential upper bound, the quotient
tends to zero. This is impossible since the mean square of a
nonzero trigonometric polynomial is positive. We can now apply
the flatness theorem of Ranjan and Shah. See also
\cite[Theorem~2.9]{Zi14}, \cite[\S6]{KP13} and \cite{Sh14}.

\begin{theorem}[{\cite[Theorem~2]{Ni05}, \cite[Theorem~4.2]{RS02},
\cite[Proposition~2.4]{Kn12}}]\label{thm:zero}
A complete simply connected noncompact harmonic manifold with
$\lim_{r\to\infty} f'(r)/f(r)=0$ is Euclidean.
\end{theorem}

Assume now that $h>0$. By \eqref{eq:e} and Tonelli's theorem,
we have
\begin{equation}\label{eq:moment}
 \begin{aligned}
 \log\frac{f(R)e^{-hR}}{f(1)e^{-h}}
   &=\int_1^R (m(r)-h)\dd r\\
   &=\int_1^\infty \bigl(\min\{t,R\}-1\bigr)a(t)\dd t .
 \end{aligned}
\end{equation}
Letting $R\to\infty$, we see that $\min\{t,R\}-1$ increases
to $t-1$. Since $a$ is integrable at infinity, by monotone
convergence \eqref{eq:limit} holds if and only if
$\int_1^\infty r a(r)\dd r<\infty$.

For example, on the real hyperbolic space of curvature $-1$,
we have $A_v(r)=(\sinh r)I$ by the Jacobi equation. Hence
\[
 f(r)=(\sinh r)^{n-1},\qquad m(r)=(n-1)\coth r,\qquad
 a(r)=\frac{n-1}{\sinh^2 r}.
\]
In this case $\sinh r$ grows exponentially as $r\to\infty$,
so $r a(r)$ is integrable on $[1,\infty)$.

\subsection{Estimates with two centers}
In the following, $C$ denotes a positive constant which may
vary from line to line. To compare $a$ at two nearby radii,
let us first estimate the shape operator $S=A_v'A_v^{-1}$
for $r\geq1$. By compactness of $M$, there is a constant
$\kappa>0$ such that the sectional curvature is bounded below
by $-\kappa^2$.

Fix $r\geq1$ and take a unit vector $u$ normal to the geodesic
at time $r$. Let $J$ be the Jacobi field with $J(0)=0$ and
$J(r)=u$. Among all normal fields with the same boundary values,
$J$ minimizes the index form
\[
       I(V,V)=\int_0^r
          \bigl(|V'|^2-\langle R_vV,V\rangle\bigr)\dd t.
\]
In fact, for any such field $V$, the field $V-J$ vanishes at
both endpoints. By integration by parts and the Jacobi equation,
we have $I(J,V-J)=0$. Moreover, $I(V-J,V-J)\geq0$ by the second
variation formula since the geodesic segment is minimizing.

Taking $V(t)=\sinh(\kappa t)u/\sinh(\kappa r)$ in the parallel
frame and using the minimizing property of $J$ and the lower
bound for the sectional curvature, we get
\[
 \langle S(r)u,u\rangle=I(J,J)
 \leq I(V,V)\leq\int_0^r(|V'|^2+\kappa^2|V|^2)\dd t
 =\kappa\coth(\kappa r).
\]
It follows that for $r\geq1$ each eigenvalue of $S(r)$ is at most
$\kappa\coth\kappa$. Since $\tr S=m\geq0$, subtracting the sum
of the other eigenvalues gives the lower bound
$-(n-2)\kappa\coth\kappa$ for each eigenvalue.

Set $L=A_v^{-1}$. From $L'=-LS$ and $a=\tr(LL^*)$ we obtain
\[
       |a'|=2|\tr(LSL^*)|
          \leq 2\|S\|_{\mathrm{op}}\tr(LL^*),
\]
where $\|\cdot\|_{\mathrm{op}}$ denotes the operator norm. Since
$\|S\|_{\mathrm{op}}$ is uniformly bounded, we get the first
inequality below. Dividing by $a$ and integrating the estimate
for $(\log a)'$ from $r$ to $r+t$ gives the second one.
\begin{equation}\label{eq:acompare}
 |a'(r)|\leq C a(r)\quad(r\geq1),\qquad
 e^{-CD}\leq a(r+t)/a(r)\leq e^{CD}
 \quad(|t|\leq D,\ r\geq D+1).
\end{equation}
In particular, taking $D=1$ and integrating the lower bound over
$0\leq t\leq1$, we get $a(r)\leq e^C\int_r^{r+1}a(t)\dd t$
for $r\geq2$. By the integrability of $a$ at infinity, we have
$a(r)\to0$ as $r\to\infty$ (see also \cite[Proposition~7.2]{KP13}).

Let $D=d(p,q)$, $r=r_p(x)$ and $s=r_q(x)$. Assume that $r\geq D+1$.
The constants in $O_D$ may depend on $D$ and the metric. The
distance from any point of the segment joining $p$ and $q$ to
$x$ belongs to $[r-D,r+D]$. By applying \eqref{eq:angular} to
$\pi_x$ along this segment and using the above comparison, we get
\[
    |N_p-N_q|=|\pi_x(p)-\pi_x(q)|
          \leq D\sup_{|t-r|\leq D}\sqrt{a(t)}
          =O_D(\sqrt{a(r)}).
\]
Thus along $x=\gamma_v(r)$ one has, uniformly in $v$,
\begin{equation}\label{eq:shift}
 \begin{aligned}
 |\partial_r\pi_q(x)|&=|d_x\pi_q(N_p-N_q)|=O_D(a(r)),\\
 s'(r)&=\langle N_q,N_p\rangle=1-\tfrac12|N_q-N_p|^2
                    =1-O_D(a(r)).
 \end{aligned}
\end{equation}
In fact, in the first equality we can replace $d_x\pi_q(N_p)$ by
$d_x\pi_q(N_p-N_q)$ since $d_x\pi_q(N_q)=0$. The estimate of
$|N_p-N_q|$ gives a second factor of $\sqrt{a(r)}$. We shall need
this extra factor when we integrate by parts in Section~\ref{sec:energy}.

\section{Changing the center}\label{sec:buse}

For any $v\in S_pX$, the Busemann function of the ray $\gamma_v$
normalized at $p$ is defined by
\begin{equation}\label{eq:busemann}
        b_v(x)=\lim_{t\to\infty}b_{v,t}(x),\qquad
        b_{v,t}(x)=d(x,\gamma_v(t))-t .
\end{equation}
In fact, by the triangle inequality, $b_{v,t}(x)$ is nonincreasing
in $t$ and $|b_{v,t}(x)|\le d(p,x)$. Hence the limit exists for
each $x$. We recall the following properties of Busemann functions.

\begin{lemma}[{\cite[Theorems~3.1 and~5.1]{RS03},
\cite[Lemma~2.10 and Proposition~2.11]{Zi14}}]\label{lem:buse}
Let $p,q\in X$. For each $v\in S_pX$, the function $b_v$ is smooth and satisfies
\[
        |\nabla b_v|=1,\qquad \Delta b_v=h,\qquad \nabla b_v(p)=-v.
\]
The map
\[
        F_{pq}:S_pX\longrightarrow S_qX,\qquad
        F_{pq}(v)=-\nabla b_v(q)
\]
is a homeomorphism. For $v\in S_pX$ and $y\in X$, we have
\begin{equation}\label{eq:cocycle}
      b_{F_{pq}(v)}=b_v-b_v(q),\qquad F_{qy}\circ F_{pq}=F_{py}.
\end{equation}
\end{lemma}

\begin{proof}
Fix a compact subset of the manifold. For all sufficiently
large $t$, one has on this set
\[
 |\nabla b_{v,t}|=1,\qquad
 \Delta b_{v,t}=m(t+b_{v,t}).
\]
By \eqref{eq:acompare} and the estimate following it, the derivative
of the mean curvature function is bounded on each half-line away
from zero. Hence $m(t+b_{v,t})$ has a uniform Lipschitz bound and
converges uniformly to $h$ as $t\to\infty$. The same holds if we
allow the initial point of the ray to vary in a compact set.
For any $0<\alpha<1$, by applying the interior Schauder estimates
\cite[Theorem~6.2]{GT01} on a slightly larger neighborhood, we get
a uniform $C^{2,\alpha}$ bound for $b_{v,t}$. Thus any sequence of
these functions with times tending to infinity has a subsequence
converging in $C^2$ on compact sets.

For fixed $v$, the limit of any such subsequence is $b_v$ by
\eqref{eq:busemann}. Hence the functions converge to $b_v$ locally
in $C^2$. In particular,
$\nabla b_v(p)=\lim_{t\to\infty}\nabla b_{v,t}(p)=-v$.
Letting the time tend to infinity in the above two equations, we
get $|\nabla b_v|=1$ and $\Delta b_v=h$. By elliptic regularity
applied to the latter equation, $b_v$ is smooth.

We claim that the two equations $|\nabla b|=1$ and $\Delta b=h$
together with $b(p)=0$ and $\nabla b(p)=-v$ determine $b_v$
uniquely. In fact, let $b$ be any smooth solution of this system.
By the completeness of $X$, the unit vector field $-\nabla b$ is
complete. Differentiating $|\nabla b|=1$, we get
$\nabla_{\nabla b}\nabla b=0$. So the integral curve of $-\nabla b$
through $p$ is just the geodesic $\gamma_v$ with initial velocity
$v$. Along this geodesic the derivative of $b$ is $-1$. Since
$b(p)=0$, one has $b(\gamma_v(t))=-t$. Since $b$ has Lipschitz
constant one, we obtain $b(x)\leq b_{v,t}(x)$ for every point
of the manifold. Letting $t\to\infty$, we have
$b(x)\leq b_v(x)$. Now $b_v-b$ is harmonic since $\Delta b_v=\Delta b=h$.
It attains its minimum zero at $p$. By the minimum principle,
$b=b_v$ on $X$.

Note that $b_v-b_v(q)$ satisfies the same two equations as $b_v$
and vanishes at $q$ with gradient $-F_{pq}(v)$. By the uniqueness
just proved, taking $q$ as the initial point we get the first
equality in \eqref{eq:cocycle}. Taking the negative gradient at
$y$ gives the second one. Since $F_{pp}$ is the identity, $F_{qp}$
is the inverse of $F_{pq}$.

Let $v_i\to v$ in $SX$ and $t_i\to\infty$. From any subsequence
of $b_{v_i,t_i}$ we can extract a further subsequence converging
in $C^2$ on compact sets. The limit satisfies the above two equations
on $X$. Since the initial points also converge, the value and
gradient of the limit at the initial point of $v$ are the prescribed
ones. Hence the limit is $b_v$. This proves $b_{v_i,t_i}\to b_v$
locally in $C^2$. Applying the same argument to $b_{v_i}$, we see
that $v\mapsto b_v$ is continuous in the local $C^2$ topology.
In particular, the change of center and its inverse are continuous.

Fix $q$. Since $\pi_q(\gamma_v(t))=-\nabla b_{v,t}(q)$ for $t>d(p,q)$,
by the above convergence and the compactness of $S_pX$ we obtain
\begin{equation}\label{eq:uniform}
             \pi_q(\gamma_v(t))\longrightarrow F_{pq}(v)
             \quad\text{uniformly for }v\in S_pX .
\end{equation}
\end{proof}

For \eqref{eq:uniform}, see also
\cite[Proposition~2.11 and Lemma~A.1]{Zi14}.

For any isometry $g$ of $X$, it follows from the definition that
$b_{d g_p v}(g x)=b_v(x)$. Taking gradients, we obtain
\begin{equation}\label{eq:equiv}
                F_{gp,gq}\circ d g_p=d g_q\circ F_{pq}.
\end{equation}
In $F_{pq}(v)=-\nabla b_v(q)$ we have differentiated with respect
to the point of the manifold, keeping $v$ fixed. We shall now
consider the differentiability of $F_{pq}$ with respect to $v$.

\section{An open set of regular directions}\label{sec:analytic}

By means of the metric we identify the Hessian of $b_v$ at
the initial point $p$ with a symmetric endomorphism $B(v)$.
Differentiating $|\nabla b_v|=1$, we get $B(v)v=0$.
We still denote by $B(v)$ its restriction to $v^\perp$. The
trace of this restriction is $h$.
For any $T>0$, let $S_{v,T}$ be the Jacobi tensor with
$S_{v,T}(0)=I$ and $S_{v,T}(T)=0$. As we shall see below,
$S_v=\lim_{T\to\infty}S_{v,T}$ exists and $S_v'(0)=-B(v)$.
We call $S_v$ the stable tensor. Putting
$\mathsf U_v(t)=S_{-v}(-t)$, we get the unstable tensor with
$\mathsf U_v'(0)=B(-v)$.

Following Knieper, we define the rank of $v$ to be
$1+\dim\ker(B(v)+B(-v))$, where the kernel is taken in $v^\perp$.
The minimum of these ranks is called the rank of $X$
\cite[Definition~3.1]{Kn12}.
In the following proposition we make no assumption on this kernel.
We need to differentiate $b_v$ with respect to $v$. Though each
$b_v$ is smooth on $X$, so far we have proved only the continuity
of $v\mapsto b_v$ in the variable $v$.

\begin{proposition}\label{prop:regular}
There is a nonempty open set $\U\subset SX$ on which $B$ is real
analytic. For each $p$ with $\U_p=\U\cap S_pX\ne\varnothing$,
$F_{pq}$ is real analytic on the same open set $\U_p$ for every
$q\in X$.
\end{proposition}

We first give a consequence of analytic stratification which
will be used twice in this paper.

\subsection{A local choice of solutions}\label{sec:selection}
Let $z$ be a point of a nonempty open coordinate set $V$ and
let $y\in\R^l$. Consider the following system of equations
\begin{equation}\label{eq:rows}
          \sum_{\nu=1}^N c_{\lambda\nu}(z)\,P_\nu(y)=0
          \qquad(\lambda\in\Lambda),
\end{equation}
where the $P_\nu$ are fixed monomials, possibly including the
constant $1$, and the $c_{\lambda\nu}$ are real analytic functions
on $V$. Suppose that for any $z\in V$ there exists a common
solution $y$. We claim that on some nonempty open subset of $V$
one can choose a solution $y=y(z)$ depending real analytically
on $z$.

Denote by $c_\lambda(z)=(c_{\lambda 1}(z),\dots,
c_{\lambda N}(z))$ the row of coefficients and set
\[
d=\max_{z\in V}\dim\operatorname{span}\{c_\lambda(z):\lambda\in\Lambda\}.
\]
If $d=0$, we may take any constant solution. Otherwise, take a
point $z_0\in V$ where the maximum is attained and choose $d$ rows
linearly independent at $z_0$. Some minor of order $d$ of these
rows is nonzero at $z_0$, hence also on a neighborhood $V_0$
of $z_0$. Thus the rows are linearly independent throughout $V_0$.
By the maximality of $d$, they span the space of all rows at each
$z\in V_0$. It suffices therefore to solve the corresponding $d$
equations on $V_0$, even if $\Lambda$ is uncountable.

The common zero set of these $d$ equations is an analytic subset
of $V_0\times\R^l$. By the stratification theorem of Bierstone and
Milman \cite[Corollary~2.11]{BM88}, it is a locally finite union of
real analytic strata. By local finiteness and second countability,
there are at most countably many such strata. Their images under
the projection to $V_0$ cover $V_0$. If the differential of the projection on each
stratum were nowhere surjective, then by Sard's theorem \cite{Sa42}
each image would have measure zero, a contradiction. Applying the
analytic submersion theorem at a point where the differential is
surjective, we obtain an analytic section over a nonempty open
subset of $V_0$. If the solution is unique, it is therefore
analytic on this open subset. The argument does not give
analyticity at a prescribed point of $V_0$.

\subsection{The Hessian from a determinant}
For any symmetric endomorphism $Y$ of $v^\perp$, denote by $J_Y$
the Jacobi tensor along $\gamma_v$ with $J_Y(0)=I$ and $J_Y'(0)=Y$.
We claim that the equations
\begin{equation}\label{eq:det}
                 \det J_Y(t)=e^{-ht}\qquad(t>0)
\end{equation}
have a unique solution $Y=-B(v)$. For the corresponding formula
for the unstable tensor, see the proof of \cite[Corollary~2.5]{Kn12}.
Here we need also the converse, i.e., we have to determine the
matrix $Y$ from the determinants alone.

\begin{proof}[Proof of Proposition~\ref{prop:regular}]
Fix $v$ and denote by $\Phi_t$ the flow of $-\nabla b_v$.
Since $X$ is complete and $-\nabla b_v$ is a unit vector field,
the flow is defined for all time. From $b_v(\Phi_t x)=b_v(x)-t$,
we see that $\Phi_t$ maps each level hypersurface of $b_v$ onto
another. Its differential maps the tangent spaces of these
hypersurfaces onto one another and preserves the unit normal
given by the generating vector field.
For any $u\in v^\perp$, vary the initial point $p$ on its level
hypersurface in the direction $u$, keeping $b_v$ fixed. Since
the orbits of $\Phi_t$ are geodesics, $J(t)=d(\Phi_t)_p u$
is a Jacobi field perpendicular to the velocity. In fact, it is
tangent to the corresponding level hypersurface of $b_v$. Moreover,
$J(0)=u$ and $J'(0)=\nabla_u(-\nabla b_v)=-B(v)u$.
Taking a parallel orthonormal frame with the velocity as the first
vector, we see that $d(\Phi_t)_p$ has diagonal blocks $1$ and
$J_{-B(v)}(t)$ and zero off-diagonal blocks. So
$\det J_{-B(v)}(t)=\det d(\Phi_t)_p$. The latter determinant is
$1$ at $t=0$ and its logarithmic derivative is
$\diver(-\nabla b_v)=-h$. By integration we get \eqref{eq:det}
for $Y=-B(v)$. Here we have used only the spatial derivatives
of $b_v$.

For any $t>0$, set $Z_t=S_{v,t}'(0)$, where $S_{v,t}$ is the
Jacobi tensor with $S_{v,t}(0)=I$ and $S_{v,t}(t)=0$.
To calculate $Z_t$, fix the endpoint $\gamma_v(t)$ and vary
the initial point on the sphere of radius $t$ about this endpoint.
The initial velocity of the unit speed segment is the negative
gradient of the distance from the endpoint. Differentiating with
respect to the initial point along the sphere, we obtain the
first equality below.
\begin{equation}\label{eq:z}
 Z_t=-\nabla^2 b_{v,t}(p)|_{v^\perp},\qquad
 \lim_{t\to\infty}Z_t=-B(v),\qquad Z_t=-t^{-1}I+O(t)\quad(t\downarrow0).
\end{equation}
The second equality follows from the local $C^2$ convergence
of $b_{v,t}$ to $b_v$ in Lemma~\ref{lem:buse}. For the last one,
let $J_0$ be the Jacobi tensor with $J_0(0)=I$ and $J_0'(0)=0$.
By the linearity of the Jacobi equation, one has
$S_{v,t}(s)=J_0(s)+A_v(s)Z_t$. Taking $s=t$, we get
$J_0(t)+A_v(t)Z_t=0$. The last equality now follows from the
expansion of the radial Jacobi tensor at zero in Section~2
and $J_0(t)=I+O(t^2)$.

For any fixed $s$, by \eqref{eq:z} we have
\[
 S_{v,t}(s)=J_0(s)+A_v(s)Z_t\to J_{-B(v)}(s)\quad(t\to\infty).
\]
Hence $S_v$ exists and $S_v'(0)=-B(v)$. For any $Y$, using
again the linearity of the equation and $J_0(t)=-A_v(t)Z_t$, we get
\begin{equation}\label{eq:jacdiff}
                   J_Y(t)=A_v(t)(Y-Z_t).
\end{equation}

Conversely, assume that \eqref{eq:det} holds. From \eqref{eq:jacdiff},
one has
\[
    \det(Y-Z_t)=e^{-ht}/f(t)>0 .
\]
By $Z_t=-A_v(t)^{-1}J_0(t)$, the symmetric matrix $Y-Z_t$
depends continuously on $t>0$. From \eqref{eq:z} we see that
it is positive definite for sufficiently small $t>0$. Since the
determinant never vanishes, no eigenvalue can change sign. Thus
$Y-Z_t$ is positive definite for every $t>0$. Passing to the
limit at infinity, we see that $Y+B(v)$ is positive semidefinite.

On the other hand, differentiating \eqref{eq:det} from the right
at $t=0$, we get $\tr Y=-h$. Since $\tr B(v)=h$, the positive
semidefinite matrix $Y+B(v)$ has trace zero and hence vanishes.
This proves $Y=-B(v)$. In particular, no uniform positive lower
bound for the eigenvalues as $t\to\infty$ is needed.

On a coordinate neighborhood in $SX$, choose a real analytic
orthonormal frame of $v^\perp$ by the Gram--Schmidt process and
extend it by parallel translation along each geodesic. The two
fundamental solutions of the Jacobi equation used above have
constant initial data in these frames. For each fixed positive
time they depend real analytically on the initial unit vector.
Indeed, the geodesic equation and the equations for parallel
translation and Jacobi fields are analytic. Along a given
geodesic segment it suffices to apply the analytic dependence
theorem successively in finitely many coordinate neighborhoods.

By linearity, the entries of the Jacobi tensor in the determinant
equation are affine functions of the independent entries of its
symmetric initial derivative. Thus the determinant is a polynomial
in these entries of degree at most the dimension of the normal
space. Its coefficients are analytic in the initial unit vector.
For all positive times we may therefore use the same finite set
of monomials, including the constant. Applying the result of the
preceding subsection, we obtain a real analytic solution on a
nonempty open subset of the coordinate neighborhood. By uniqueness
this solution is the negative of the restriction of the Busemann
Hessian to the normal space. Since the Hessian vanishes in the
geodesic direction, we obtain the first assertion of the
proposition.

\smallskip
\noindent\emph{Passage from a small ball to an arbitrary point.}
Fix $p$ with $\U_p\ne\varnothing$ and take any $v_0\in\U_p$.
For $x$ near $p$, denote by $x(s)$, $0\leq s\leq1$, the straight
line segment from $p$ to $x$ in a real analytic coordinate system.
For $v$ near $v_0$, set $w(s)=-\nabla b_v(x(s))$.
From \eqref{eq:cocycle}, we have $b_{w(s)}=b_v-b_v(x(s))$ on $X$.
Hence $b_v$ and $b_{w(s)}$ have the same Hessian at $x(s)$, i.e.,
$B(w(s))$. By differentiating $w(s)$ and $b_v(x(s))$ along the
segment, we get
\begin{equation}\label{eq:ode}
 \nabla_s w=-B(w)\dot x,\qquad
 \frac{d}{ds} b_v(x(s))=-\langle w,\dot x\rangle,\qquad
 w(0)=v,\quad b_v(x(0))=0 .
\end{equation}
For $(v,x)=(v_0,p)$, the curve $w(s)$ reduces to the point $v_0$.
By Lemma~\ref{lem:buse} and the compactness of $[0,1]$, the whole
curve lies in $\U$ for all $(v,x)$ sufficiently close to this pair.
In local coordinates on $SX$, \eqref{eq:ode} is a system of ordinary
differential equations with analytic coefficients. By uniqueness
and the analytic dependence of the solution on its initial values
and parameters, $b_v(x(1))=b_v(x)$ is real analytic in $(v,x)$
near $(v_0,p)$.

If $q$ is far from $p$, the lifted curve may leave $\U$.
To pass from a small ball about $p$ to a neighborhood of $q$,
we consider the Fourier coefficients of $b_v(x)$ in the angular
variables.
Since $\Delta b_v=h$, all the coefficients of nonzero frequency
are harmonic in $x$. We shall use the following estimate for
harmonic functions.

In the global normal coordinates centered at $p$, take a bounded
open ball $\Omega$, a compact set $K\subset\Omega$ and an open
ball $B_0\subset K$. For any harmonic function $u$ on $\Omega$,
one has
\[
     \partial_i(\sqrt{\det g}\,g^{ij}\partial_j u)=0,
\]
where $(g^{ij})=(g_{ij})^{-1}$ and we sum over repeated indices.
Since the coefficient matrix is uniformly positive definite and
Lipschitz on $\overline\Omega$, by a result of Logunov and
Malinnikova \cite[Corollary~2.2.3]{LM20} we have
\begin{equation}\label{eq:propagation}
     \sup_K|u|\leq C\bigl(\sup_{B_0}|u|\bigr)^\alpha
                       \bigl(\sup_{\Omega}|u|\bigr)^{1-\alpha},
          \qquad 0<\alpha<1 .
\end{equation}
Here $C$ and $\alpha$ in \eqref{eq:propagation} depend only on
$B_0$, $K$, $\Omega$ and the metric. In particular they are
independent of $u$. For a complex-valued function $u$, we apply
the estimate to the real and imaginary parts separately and
enlarge $C$ if necessary.

Let $k=n-1$ and take real analytic coordinates $v=v(z)$,
$z\in[-1,1]^k$, with $v(0)=v_0$. By the joint analyticity proved
above, after rescaling the coordinates we may assume that the
power series of $b_{v(z)}(x)$ at $(0,p)$ converges absolutely
and uniformly on the closed complex polydisk $|z_i|\leq 2$
for all $x$ in a small closed ball about $p$. For any
$\theta\in\R^k$, set $z(\theta)=(\cos\theta_1,\ldots,\cos\theta_k)$.
Consider the Fourier coefficients
\begin{equation}\label{eq:fourier}
 u_j(x)=(2\pi)^{-k}\int_{[0,2\pi]^k}
        b_{v(z(\theta))}(x)e^{-i j\cdot\theta}\dd\theta,
          \qquad j\in\Z^k .
\end{equation}
For any $j\in\Z^k$, one has $|u_j(x)|\leq d(p,x)$. By the local
estimates in Lemma~\ref{lem:buse}, we can differentiate twice under
the integral sign with respect to $x$. For $j\ne0$, the $j$th
Fourier coefficient of the constant $h$ is zero. Hence $u_j$ is
harmonic in $x$.

Take $B_0$ in the above small ball and choose $c>0$ such that
$\cosh(2c)<2$. For real $\xi,\eta$, one has
$|\cos(\xi+i\eta)|\leq\cosh\eta$. Hence the above power series
gives a holomorphic extension of $\theta\mapsto b_{v(z(\theta))}(x)$
to the strip $|\operatorname{Im}\theta_i|<2c$, bounded uniformly
for $x\in B_0$. For each $i$, we translate the contour of
integration in $\theta_i$ by $-ic\,\operatorname{sgn}(j_i)$.
By periodicity, the integrals on the two vertical sides cancel.
In this way we get
\[
      \sup_{B_0}|u_j|\leq C e^{-c|j|_1},\qquad
      |j|_1=|j_1|+\cdots+|j_k|.
\]

Now fix any $q\in X$ and take $\rho>0$ sufficiently small. Enlarge
$\Omega$ so that there exists a compact set $K\Subset\Omega$
containing both $\overline{B_0}$ and $\overline{B(q,2\rho)}$ in its
interior. For $j\ne0$, we apply \eqref{eq:propagation} with the
above bound on $B_0$ and the estimate
$\sup_\Omega |u_j|\leq\sup_\Omega d(p,\cdot)<\infty$.
From the resulting bound on $K$ and the interior gradient estimate
for harmonic functions, we obtain
\[
  \sup_{B(q,\rho)}|\nabla u_j|
       \leq C_{q,\rho}\sup_{B(q,2\rho)}|u_j|
       \leq C'_q e^{-\alpha c |j|_1}.
\]
Here the constants and $\alpha>0$ are independent of $j$. The
constant Fourier coefficient $u_0$ is smooth by elliptic regularity,
since its Laplacian is constant.

By comparison with $\sum_j e^{-\alpha c |j|_1/2}$, both the Fourier
series $\sum_{j\in\Z^k} u_j(x)e^{ij\cdot\theta}$ and the series
obtained by taking the spatial gradient converge absolutely and
uniformly for $x\in B(q,\rho)$ and
$|\operatorname{Im}\theta_i|\leq\alpha c/2$. For real arguments
the sum agrees with $b_{v(z(\theta))}(x)$, since these two continuous
functions on the torus have the same Fourier coefficients.
Taking the spatial gradient term by term at $q$, we see that
$\nabla b_{v(z(\theta))}(q)$ is real analytic in $\theta$.
Since the cosine function has an analytic local inverse at $\pi/2$,
it follows that $-\nabla b_v(q)$ is real analytic in $v$ near $v_0$.

As $v_0\in\U_p$ was arbitrary, $F_{pq}$ is real analytic on
$\U_p$ for any $q\in X$. Note that the width of the strip may
depend on $q$, whereas the open set $\U_p$ is fixed.
\end{proof}

\section{A common constraint on the angular differentials}\label{sec:energy}

Take a point $p$ such that $\U_p\ne\varnothing$. By the round
metric we identify $T_vS_pX$ with $v^\perp\subset T_pX$. For
$x=\gamma_v(r)$, set
\begin{equation}\label{eq:Cr}
 C_r(v)=d_x\pi_p(d_x\pi_p)^*=(A_v(r)^*A_v(r))^{-1}
                  \quad\text{on }T_vS_pX .
\end{equation}
With respect to a round orthonormal frame on the unit sphere,
$C_r(v)$ is the inverse of the matrix of the metric induced by
the radial parametrization of the sphere of radius $r$. In
particular, $C_r(v)$ is positive definite and $\tr C_r(v)=a(r)$.
For any smooth map $P$ from an open subset of $S_pX$ to a
Euclidean space, by the chain rule we have
\begin{equation}\label{eq:pull}
       |d_x(P\circ\pi_p)|^2=\tr(D_vP\,C_r(v)\,D_vP^*).
\end{equation}
Here $D$ denotes the differential on the unit sphere and $d$
the differential with respect to $x$ on $X$.

Knieper and Peyerimhoff \cite[(7.3)]{KP13} extend the above
operator by zero in the radial direction and integrate it over
the unit sphere. In our case we fix the direction and integrate
with respect to the radius, adding one to the weight occurring
in \eqref{eq:moment}. In this way we obtain at $v$ a single
operator with which we can compare the right-hand sides of
\eqref{eq:pull} for different choices of $P$.

\begin{proposition}\label{prop:constraint}
Suppose that $\int_1^\infty r a(r)\dd r=\infty$. For every
$v\in\U_p$, the set of endomorphisms of $T_vS_pX$ defined by
\begin{equation}\label{eq:constraint}
 \HH(v)=\left\{H=H^*\geq0:
      \tr\bigl(D_vF_{pq}\,H\,D_vF_{pq}^*\bigr)=1
                    \ \text{for every }q\in X\right\}
\end{equation}
is nonempty. Every $H\in\HH(v)$ has trace one.
\end{proposition}

\begin{proof}
Taking $q=p$ gives the assertion on the trace. For $T>1$, set
\begin{equation}\label{eq:average}
 w_T(r)=\min\{r,T\},\quad
 L_T=\int_1^\infty w_T(r)a(r)\dd r,\quad
 H_T(v)=L_T^{-1}\int_1^\infty w_T(r)C_r(v)\dd r.
\end{equation}
Note that $H_T$ and $L_T$ are independent of $q$. For fixed
$T$, by the positivity of the angular operator we have
$\|w_T(r)C_r(v)\|_{\mathrm{op}}\leq T a(r)$. Since $T a(r)$ is
integrable, the integral defining $H_T(v)$ converges. Applying
the dominated convergence theorem in a local orthonormal frame,
we see that $H_T$ is continuous. Moreover, $H_T$ is positive
definite and has trace one. By our assumption and monotone
convergence, $L_T\to\infty$ as $T\to\infty$.

For any fixed $b\geq1$ and any bounded measurable function
$\varepsilon$ with $\varepsilon(r)\to0$ as $r\to\infty$,
one has
\begin{equation}\label{eq:little}
         \int_b^\infty w_T(r)a(r)|\varepsilon(r)|\dd r=o(L_T).
\end{equation}
In fact, for any $\delta>0$, take $R>b$ such that
$|\varepsilon(r)|\leq\delta$ for $r\geq R$. Since $w_T(r)\leq r$,
the integral over $[b,R]$ is bounded independently of $T$ and
hence is $o(L_T)$. The integral over $[R,\infty)$ is bounded
by $\delta L_T$. Letting $\delta$ tend to zero gives the
assertion.

\smallskip
\noindent\emph{Changing the radial variable.}
Fix $q\in X$ and set $D=d(p,q)$,
$s=s(r,v)=d(q,\gamma_v(r))$. Since $a(r)\to0$, we can take
$b>D+1$ sufficiently large so that by \eqref{eq:shift} we have
$\partial_r s\geq1/2$ for all $r\geq b$ and all $v$. Here
$b$ and the constants in the estimates below may depend on $q$.
We keep this center fixed as $T$ tends to infinity. We claim
that
\begin{equation}\label{eq:mass}
           \int_b^\infty w_T(r)a(s(r,v))\dd r
                   =L_T+o(L_T)
\end{equation}
uniformly in $v$. In order to change the variable of integration
from $r$ to $s$, let us first multiply the integrand by
$s'=\partial_r s$. By \eqref{eq:acompare}, \eqref{eq:shift}
and \eqref{eq:little}, the absolute value of the difference of
the two integrals is bounded by
\[
 C_D\int_b^\infty w_T(r)a(r)^2\dd r=o(L_T).
\]
For fixed $v$, the function $r\mapsto s(r,v)$ is strictly
increasing on $[b,\infty)$ and tends to infinity. By the triangle
inequality, its inverse $r=r(s,v)$ satisfies $|r-s|\leq D$.
Hence $|w_T(r(s,v))-w_T(s)|\leq D$. Since
$1<b-D\leq s(b,v)\leq b+D$, we get
\[
 \left|\int_{s(b,v)}^\infty w_T(r(s,v))a(s)\dd s-L_T\right|
 \leq D\int_{b-D}^\infty a(s)\dd s+\int_1^{b+D}s a(s)\dd s .
\]
The right-hand side is bounded independently of $v$ and $T$.
Combining the two estimates, we obtain \eqref{eq:mass}.

\smallskip
\noindent\emph{Comparison with the limiting map.}
Set $P=F_{pq}$. On the cone consisting of the points
$x=\gamma_v(r)$ with $v\in\U_p$, put $V(x)=P(\pi_p(x))$
for $r>0$. For $r\geq b$, set
\[
             W(x)=\pi_q(x),\qquad Z(x)=W(x)-V(x).
\]
We regard these maps as functions with values in $T_qX$. On
each ray, $V$ is constant. By \eqref{eq:uniform}, $W$ converges
to $V$ as $r\to\infty$. Integrating the first estimate in
\eqref{eq:shift} from $r$ to infinity along the ray, we get
\[
  |Z(\gamma_v(r))|
    =\left|\int_r^\infty \frac{d}{dt}W(\gamma_v(t))\dd t\right|
    \leq C_D\int_r^\infty a(t)\dd t=C_D(m(r)-h).
\]
Let us compare the differentials of $W$ and $V$ on a smaller
cone. For any compact subset $K\subset\U_p$, take a smooth
function $\eta$ on $S_pX$ with support in $\U_p$ and equal to
one in a neighborhood of $K$. We denote by $\eta$ also the
function $\eta\circ\pi_p$. On the support of $\eta$ and for
the above range of radii, we have
\begin{equation}\label{eq:cone}
 \begin{aligned}
    |dW|+|dV|+|d\eta|&\leq C\sqrt{a(r)},\\
    |\Delta W|+|\Delta V|+|\partial_r Z|&\leq C a(r).
 \end{aligned}
\end{equation}
Here the constant $C$ may depend on $p$, $q$ and $\eta$.
For $W$ the estimates follow from \eqref{eq:angular} and
\eqref{eq:acompare}. Since $\partial_r V=0$, we get from
\eqref{eq:shift} the estimate for $\partial_r Z$. To compute the
Laplacian of $V$, extend $P$ by radial projection to a neighborhood
in $T_pX$ of the angular support of $\eta$. For any orthonormal
basis $e_1,\ldots,e_n$ of $T_xX$, one has
\[
 \Delta V=DP(\Delta\pi_p)+
       \sum_{i=1}^n D^2P(d\pi_p(e_i),d\pi_p(e_i)).
\]
Here $DP$ and $D^2P$ denote the derivatives of the extension at
$\pi_p(x)$. By Proposition~\ref{prop:regular}, these derivatives
are bounded on the compact angular support of $\eta$. Applying
the chain rule also to the cutoff function and using the estimate
for the differential of the angular map, we obtain \eqref{eq:cone}.

Set $\dd\nu=\dd r\dd\sigma_p(v)$ and
$\rho_T=w_T/(\omega_{n-1}f)$. From \eqref{eq:polar}, we get
$w_T\dd\nu=\rho_T\dd\vol_X$. For $r\ne T$, one has
\[
      \nabla\rho_T=\frac{w_T'-m w_T}{\omega_{n-1} f}\,N_p.
\]
Denote by $Z^\beta$ the components of $Z$ with respect to an
orthonormal basis of $T_qX$. We extend the products containing
the cutoff function by zero outside the cone. We apply the
divergence theorem to $\rho_T\eta^2\sum_\beta Z^\beta\nabla Z^\beta$
on the annulus $b<r<R$.
If $b<T<R$, we apply the theorem separately on $b<r<T$ and
$T<r<R$. The two boundary integrals at $r=T$ cancel by the
continuity of $w_T$. Since the area element is
$\omega_{n-1}f(r)\dd\sigma_p$ on the sphere $r=\mathrm{const}$,
we get
\begin{equation}\label{eq:ibp}
\begin{aligned}
 \int_{b<r<R} w_T\eta^2|dZ|^2\dd\nu
 &=\left[w_T\int_{S_pX}\eta^2
             \langle Z,\partial_r Z\rangle\dd\sigma_p\right]_{b}^{R}\\
 &\quad-\int_{b<r<R} w_T
     \left\langle Z,\eta^2\Delta Z+2\eta\,dZ(\nabla\eta)\right\rangle\dd\nu\\
 &\quad-\int_{b<r<R}(w_T'-m w_T)\eta^2
                \langle Z,\partial_r Z\rangle\dd\nu .
\end{aligned}
\end{equation}

Fix $T$ and let $R\to\infty$. By \eqref{eq:cone} and $|Z|\leq2$,
the boundary integral over the outer sphere is bounded in absolute
value by $CTa(R)$, which tends to zero. Since $w_T(b)\leq b$,
the integral over the inner sphere is bounded independently of
$T$. In the last integral of \eqref{eq:ibp} we use
$|\partial_r Z|\leq C a(r)$. The estimate
$|dZ|\leq C\sqrt{a(r)}$ alone does not give the required
integrability. In fact, since $|w_T'|\leq 1\leq w_T$ and $m$ is
bounded on the interval of integration, both volume integrals on
the right converge absolutely for fixed $T$. Using the above
estimate for the difference of the two maps, we obtain
\[
 \int_{r>b}w_T\eta^2|dZ|^2\dd\nu
 \leq C_b+C\int_b^\infty w_T(r)a(r)\bigl(m(r)-h\bigr)\dd r .
\]
Letting $T\to\infty$ and noting that $\eta=1$ on $K$, we get
from \eqref{eq:little}
\begin{equation}\label{eq:L2}
       \int_K\int_b^\infty w_T |dW-dV|^2\dd r\dd\sigma_p=o(L_T).
\end{equation}
By the first derivative estimates, the same integral with
$(|dW|+|dV|)^2$ in place of $|dW-dV|^2$ is $O(L_T)$.
Hence by the Cauchy--Schwarz inequality we have
\[
  \int_K\int_b^\infty w_T
       \bigl|\,|dW|^2-|dV|^2\,\bigr|\dd r\dd\sigma_p=o(L_T).
\]
For any $v\in K$, it follows from \eqref{eq:pull} that
\[
  \tr(D_vP\,H_T(v)\,D_vP^*)
     =\frac{1}{L_T}\int_1^\infty w_T(r)|d_{\gamma_v(r)}V|^2\dd r.
\]
Before division by $L_T$, the integral over $[1,b]$ is bounded
uniformly on $K$, since $w_T(r)\leq b$ on this interval. In the
integral over $[b,\infty)$, replace $|dV|^2$ by $|dW|^2$.
By the preceding inequality, the error tends to zero in
$L^1(K,\sigma_p)$ after division by $L_T$. From \eqref{eq:angular}
we have $|dW|^2=a(s)$. Thus by \eqref{eq:mass},
\begin{equation}\label{eq:L1}
 \int_K\left|\tr(D_vF_{pq}\,H_T(v)\,D_vF_{pq}^*)-1\right|
                  \dd\sigma_p(v)\longrightarrow0 .
\end{equation}

\smallskip
\noindent\emph{All centers for a fixed direction.}
Suppose that $\HH(v_0)$ is empty for some direction in the
given open set. At $v_0$ consider the compact set of positive
semidefinite matrices of trace one. The equation corresponding
to each $q$ defines a closed subset of this compact set. Since
the intersection of all these subsets is empty, there exist
finitely many points $q_1,\ldots,q_l$ for which the corresponding
equations have no common solution of this form.

Take a local orthonormal frame near $v_0$. In this frame
consider the continuous function
\[
 (v,H)\longmapsto
 \sum_{i=1}^l\left|\tr(D_vF_{p q_i}\,H\,D_vF_{p q_i}^*)-1\right|.
\]
At $v_0$ the minimum of this function over all the above matrices
$H$ is positive, say $2\delta$. By compactness, the sum is at
least $\delta$ for all such $H$ and all $v$ in a sufficiently
small closed coordinate ball $K$ about $v_0$ in $\U_p$.
Since the same $H_T(v)$ can be substituted for $H$ in each of
the $l$ terms, by integration over $K$ we get
\[
  0<\delta\,\sigma_p(K)\leq
     \sum_{i=1}^{l}\int_K
       \left|\tr(D_vF_{p q_i}\,H_T(v)\,D_vF_{p q_i}^*)-1\right|
                     \dd\sigma_p(v)\longrightarrow 0 .
\]
Here we have used \eqref{eq:L1} for each of the finitely many
centers. This is a contradiction. In particular, we need no
pointwise limit of $H_T$ and no uniform estimate with respect
to $q$.
\end{proof}

\section{Directions with bounded differential}\label{sec:horizontal}

Denote by $\Gamma$ the group of deck transformations of $X\to M$.
Then $M=X/\Gamma$ and $\Gamma$ acts isometrically on $X$.
For the induced action of $\Gamma$ on $S_pX$, we put
\begin{equation}\label{eq:action}
 G_g(v)=d g_{g^{-1}p}\bigl(F_{p,g^{-1}p}(v)\bigr).
\end{equation}
In fact, $F_{p,g^{-1}p}(v)$ gives the direction of the ray
determined by $v$ as seen from $g^{-1}p$. Applying the differential
of $g$ to this vector, we get $G_g(v)\in S_pX$. From
\eqref{eq:cocycle} and \eqref{eq:equiv} we have
\begin{equation}\label{eq:transport}
       F_{pq}\circ G_g=d g_{g^{-1}q}\circ F_{p,g^{-1}q}.
\end{equation}
It follows that $G_gG_k=G_{gk}$ and $G_g^{-1}=G_{g^{-1}}$.
In particular, $G_g$ is a homeomorphism of $S_pX$. It is real
analytic on $\U_p$.

In this section we assume that the first moment \eqref{eq:first}
is infinite. For any $H$ satisfying \eqref{eq:constraint}, at
least one eigenvalue is positive. Since some of the eigenvalues
may vanish, we first consider the restriction of $D_vF_{pq}$ to
the image of such an operator. On this subspace the norm of the
differential is bounded independently of $q$. We want $D_vG_g$ to map
the subspace at $v$ onto the one at $G_g(v)$ whenever both are
defined. For this purpose we shall take the span of the images
of all smooth local sections.

\begin{lemma}\label{lem:distribution}
Some nonempty open set $U\subset\U_p$ admits a smooth distribution
$E$ of positive rank with the following properties.
\begin{enumerate}
\item For each compact set $K\subset U$, there is a constant $c_K$ such that
\begin{equation}\label{eq:bound}
       |D_vF_{pq}\,u|\leq c_K|u|
       \qquad (v\in K,\ u\in E(v),\ q\in X).
\end{equation}
The same estimate holds for $D_vG_g$, uniformly in $g\in\Gamma$.
\item If $v$ and $G_g(v)$ both belong to $U$, then
\begin{equation}\label{eq:invariance}
                  D_vG_g\,E(v)=E(G_g(v)).
\end{equation}
\end{enumerate}
\end{lemma}

\begin{proof}
By a smooth distribution we mean a family of tangent subspaces
of constant dimension admitting smooth local frames.
First we show that there exists a smooth local section of the
family of operators in the preceding proposition. Take a real
analytic orthonormal frame on a coordinate ball in $\U_p$. With
respect to this frame, any positive semidefinite operator can
be written as $H=LL^*$, where $L$ is a real square matrix of
order $n-1$. For each $q$, the equation
\[
                   |D_vF_{pq}\,L|^2=1
\]
is a polynomial equation in the entries of $L$ with real
analytic coefficients in $v$. By Proposition~\ref{prop:constraint},
for any $v$ we can choose $L$ satisfying these equations
simultaneously for all $q$. Applying the result of
Section~\ref{sec:selection} and taking the product of the resulting
matrix with its adjoint, we obtain a real analytic section
$v\mapsto H(v)\in\HH(v)$ on a nonempty open subset of the ball.

For any $v\in\U_p$, denote by $E(v)$ the span of the subspaces
$\im H(v)$, where $H$ runs through the smooth local sections of
$\HH$ defined in a neighborhood of $v$. In case there is no such
section, we put $E(v)=\{0\}$.

Suppose that $v$ and $y=G_g(v)$ belong to $\U_p$. We claim that
$D_vG_g$ maps $E(v)$ onto $E(y)$. In fact, $G_g$ and
$G_{g^{-1}}$ are inverse to each other and are real analytic
in neighborhoods of $v$ and $y$, respectively. For any smooth
local section $H$ of $\HH$ near $v$, define $\widetilde H$
near the image point by
\begin{equation}\label{eq:push}
    \widetilde H(G_g(z))=D_zG_g\,H(z)\,D_zG_g^* .
\end{equation}
Then $\widetilde H$ is smooth and positive semidefinite.
At $z=v$, by differentiating \eqref{eq:transport} and using
the fact that a linear isometry preserves the trace under
conjugation, we get
\[
 \begin{aligned}
 \tr(D_yF_{pq}\,\widetilde H(y)\,D_yF_{pq}^*)
  &=\tr\bigl(D_v(F_{pq}\circ G_g)\,H(v)\,D_v(F_{pq}\circ G_g)^*\bigr)\\
  &=\tr\bigl(D_vF_{p,g^{-1}q}\,H(v)\,D_vF_{p,g^{-1}q}^*\bigr)=1 .
 \end{aligned}
\]
The same equality holds at all points of the neighborhood for
any $q$, in particular for $q=p$. Hence $\widetilde H$ is a
smooth local section of $\HH$. Since $D_vG_g$ is invertible,
its adjoint is surjective. From \eqref{eq:push} we get
$\im\widetilde H(y)=D_vG_g(\im H(v))$. Taking the span over
all such $H$, we have $D_vG_g E(v)\subset E(y)$. Replacing the
deck transformation by $g^{-1}$, we obtain the reverse inclusion.

Take $v_0\in\U_p$ at which $\dim E(v)$ is maximal and set
$d=\dim E(v_0)$. By the existence of a local analytic section
of trace one, we have $d>0$. Take smooth local sections
$H_1,\ldots,H_l$ near $v_0$ such that their images at $v_0$
span $E(v_0)$. Denote by $H_0$ their arithmetic mean, which
is also a section by convexity.
Note that the kernel of a sum of positive semidefinite operators
is the intersection of their kernels. In fact, for any
$x\in\ker H_0(v_0)$ one has
$\sum_{i=1}^l\langle H_i(v_0)x,x\rangle=0$. By semipositivity
each summand vanishes, which implies $H_i(v_0)x=0$ for every $i$.
Taking orthogonal complements, we get $\im H_0(v_0)=E(v_0)$.
Thus some minor of $H_0$ of order $d$ is nonzero at $v_0$.
Take a neighborhood $U$ of $v_0$ on which this minor does not
vanish. Then $H_0(v)$ has rank at least $d$ on $U$. Since
$\im H_0(v)\subseteq E(v)$ and $\dim E(v)\le d$, the rank is
exactly $d$ and $\im H_0(v)=E(v)$ on $U$. The $d$ columns of
$H_0$ corresponding to the above minor give a smooth frame
for $E$ on $U$.

For any compact subset $K$ of $U$, the $d$ positive eigenvalues
of $H_0$ have a common lower bound $\delta_K>0$ by continuity.
At each point of $K$, take an orthonormal basis $u_1,\ldots,u_d$
of the image of $H_0$ consisting of eigenvectors with eigenvalues
$\lambda_1,\ldots,\lambda_d$, respectively. From
\eqref{eq:constraint} we have
\[
       1=\sum_{i=1}^d\lambda_i|D_vF_{pq}\,u_i|^2
          \geq \delta_K\sum_{i=1}^d|D_vF_{pq}\,u_i|^2 .
\]
Writing $u$ in this basis and using the Cauchy--Schwarz
inequality, we get \eqref{eq:bound} with $c_K=\delta_K^{-1/2}$.
By \eqref{eq:action}, the estimate also holds for $G_g$.
Note that for this estimate we only assume that the initial
point belongs to $K$. In \eqref{eq:invariance} we require that
both the point and its image belong to $U$.
\end{proof}

\subsection{A local obstruction to concentration}
We call a piecewise smooth curve in $U$ \emph{horizontal} if its
tangent vector on each smooth piece belongs to $E$. Let $\gamma$
be such a curve contained in a compact subset $K\subset U$. From
\eqref{eq:bound} the length of $G_g\circ\gamma$ in the round
metric is at most $c_K$ times the length of $\gamma$, for any
$g\in\Gamma$. If $E(v)$ is a proper subspace of $T_vS_pX$, we
cannot conclude from this estimate alone that the family $G_g$
is equicontinuous on $U$. We shall first find local submanifolds
on which any two sufficiently close points can be joined by a
short horizontal curve.

\begin{proposition}\label{prop:nocollapse}
Suppose the divergence assumption in
Proposition~\ref{prop:constraint} holds. Let $U$ be as in
Lemma~\ref{lem:distribution}. Then for every $v_*\in U$,
\begin{equation}\label{eq:separation}
     \inf_{g\in\Gamma}\int_{S_pX}|G_g(v)-v_*|^2\dd\sigma_p(v)>0.
\end{equation}
In particular, no sequence of the maps $G_g$ can converge almost
everywhere to the constant map $v\mapsto v_*$.
\end{proposition}

\begin{proof}
Fix $v_*\in U$. If $G_{g_j}(v)\to v_*$ almost everywhere for
some sequence $(g_j)$, then the corresponding integrals in
\eqref{eq:separation} tend to zero by dominated convergence, as
the integrands are bounded by four. So it suffices to prove
the positive lower bound.

Suppose to the contrary that the infimum is zero. For each $j$,
take $g_j$ for which the integral is less than $2^{-j}$ and put
$G_j=G_{g_j}$. Since $\sum_j 2^{-j}<\infty$, by Tonelli's theorem
we have $\sum_j|G_j(v)-v_*|^2<\infty$ for almost every $v$.
In particular, $G_j(v)\to v_*$ almost everywhere.

\smallskip
\noindent\emph{The local slices.}
Take a smooth local frame $Y_1,\ldots,Y_d$ for $E$. Denote by
$\mathcal L$ the family of subspaces spanned at each point by the
values of the $Y_i$ and their iterated Lie brackets. Take a point
where the dimension of this span is maximal. Some of the fields
and their brackets form a basis of $\mathcal L$ at this point.
They are still linearly independent in a neighborhood of this
point and hence give a frame for $\mathcal L$ there. Expressing
two smooth sections in terms of this frame and applying the
product rule, we see that their Lie
bracket is also a section of $\mathcal L$. By the Frobenius
theorem, there exists a coordinate box $Q\Subset U$ with
coordinates $(z,t)$ such that $\mathcal L$ is the tangent
distribution of the slices $t=\text{constant}$. Here $Q\Subset U$
means that $\overline Q$ is compact and contained in $U$.
The dimension of a slice is $k=\dim\mathcal L\geq d>0$.
Along any horizontal curve in $Q$ the transverse coordinates
have zero derivative on each smooth piece. Hence the curve
lies in one slice. We shall use $Q$ in the domain of the maps,
so there is no need to assume that $v_*$ belongs to $Q$.

Since the $Y_i$ are tangent to each slice, taking their Lie
brackets commutes with restriction to the slice. Thus the
restrictions of the $Y_i$ and their iterated brackets span the
tangent space of the slice at every point. By the
Rashevskii--Chow theorem \cite[Theorem~3.31(ii)]{ABB20}, the
horizontal distance on each slice induces its usual topology.
For completeness we give a direct proof of the local assertion
used below. For any point $x$ of the slice and any
$\varepsilon>0$, the points which can be joined to $x$ by
piecewise smooth horizontal curves of length less than
$\varepsilon$ form a set containing a neighborhood of $x$ in
the slice.

Fix a point $x$ of the slice and take a compact neighborhood
of $x$ in $Q$. Let $M_0$ be an upper bound for the norms of
the frame fields on this neighborhood.
Fix a sufficiently small $\tau>0$ and let $\psi$ be any finite
composition of the local flows of the $Y_i$. Denote the flow
times by $t_1,\ldots,t_k$, where in this paragraph the number
of factors is arbitrary, independently of the dimension of the
slice. We require only that $\sum_{j=1}^k |t_j|<\tau$.
We claim that as $i$ and $\psi$ vary, the vectors
\[
             (D_x\psi)^{-1}Y_i(\psi(x))
\]
span $\mathcal L(x)$. In fact, since the flows preserve the slice
through $x$, the span is contained in $\mathcal L(x)$. Conversely,
fix any finite sequence of the frame fields. The mixed derivatives
of the above pullback at $t_1=\cdots=t_k=0$ belong to the same
span, since they are limits of linear combinations of the displayed
vectors and the span is closed. Differentiating the pullback of
a vector field $Z$ by the flow of $Y$ at time zero gives $[Y,Z]$.
Thus the span contains the values at $x$ of the nested brackets
of the $Y_i$ of every order. By the Jacobi identity these values,
together with the fields themselves, span $\mathcal L(x)$.

Let $\delta$ be the smaller of $\varepsilon$ and the distance
from $x$ to the boundary of the chosen neighborhood. Take $\tau$
so small that $2kM_0\tau<\delta$, where $k$ again denotes the
dimension of the slice. Choose a basis consisting of vectors of
the form $(D_x\psi)^{-1}Y_i(\psi(x))$. Denote the corresponding
pairs by $(\psi_i,Y_{a_i})$ and set
\[
       P_i(s_i)=\psi_i^{-1}\circ\exp(s_iY_{a_i})\circ\psi_i
             \qquad(1\leq i\leq k).
\]
Here $\exp(sY)$ denotes the time-$s$ flow of $Y$. Consider
\[
       (s_1,\ldots,s_k)\longmapsto P_k(s_k)\circ\cdots\circ P_1(s_1)(x).
\]
Since each $P_i(0)$ is the identity, the columns of the
differential at the origin are just the above basis vectors.
By the inverse function theorem, the image contains a neighborhood
of $x$ in the slice. Following the successive flows, including
those occurring in each $\psi_i^{-1}$, we obtain a piecewise
smooth horizontal curve from $x$ to the image point. As long
as this curve stays in the chosen neighborhood, its length is
bounded by
\[
          M_0\left(2k\tau+\sum_{i=1}^k|s_i|\right).
\]
Take the parameters sufficiently close to zero so that this
upper bound is less than $\delta$. If the curve met the boundary,
its length up to the first point of contact would be at least
$\delta$. Applying the same estimate to this part of the curve,
we get a contradiction. Thus the whole curve stays in the
neighborhood and has length less than $\varepsilon$.

\smallskip
\noindent\emph{Uniform convergence on one slice.}
Let $x$ and $y$ be joined by a horizontal curve of length $L$
in $Q$. Applying Lemma~\ref{lem:distribution}(i) with
$K=\overline Q$, we see that the distance between $G_g(x)$ and
$G_g(y)$ is at most $c_{\overline Q}L$ for any $g$. By the above
construction, the restrictions of the maps $G_g$ to each slice
are equicontinuous in the ordinary topology of the slice.
Here we have made no assumption on where $G_g$ maps $Q$.

In the coordinates $(z,t)$ the round measure has a smooth
positive density. By Fubini's theorem, for almost every $t$ the
sequence $G_j$ converges to $v_*$ almost everywhere on the
corresponding slice. Take such a slice $S$. If there are no
transverse coordinates, take $S=Q$. Then
$D=\{z\in S:G_j(z)\to v_*\}$ is dense in $S$. We claim that
for any compact subset $A\subset S$,
\begin{equation}\label{eq:slice}
                  \sup_{z\in A}|G_j(z)-v_*|\longrightarrow0 .
\end{equation}
In fact, for any $\varepsilon>0$, each point of $A$ has a
neighborhood in $S$ on which the oscillation of $G_j$ is less
than $\varepsilon$ for all indices. Take a finite covering of
$A$ by such neighborhoods and choose a point of $D$ in each
of them. For all sufficiently large $j$, we have
$|G_j(w)-v_*|<\varepsilon$ at each of the chosen points $w$.
Hence $|G_j(z)-v_*|<2\varepsilon$ for all points of $A$.

\smallskip
\noindent\emph{Lifting a short curve.}
Fix $x\in S$ and take a closed coordinate box $K\subset Q$
containing $x$ in its interior. In a neighborhood of $v_*$,
take a smooth section $Y$ of $E$ such that $Y(v_*)\ne0$.
Denote by $\Psi_s$ its local flow. Since $G_j(x)\to v_*$, we
can take $s_1>0$ so small that for all sufficiently large $j$
the curves
\[
       \beta_j(s)=\Psi_s(G_j(x)),\qquad 0\leq s\leq s_1,
\]
are contained in a fixed compact neighborhood $K_*\subset U$
of the limiting initial point. These curves are horizontal and
their speeds have a common upper bound $A_*>0$.

Set $\alpha_j=G_j^{-1}\circ\beta_j$. For $0\leq s\leq s_1$,
by Lemma~\ref{lem:distribution}(i) applied to $g_j^{-1}$, we have
\[
    |\alpha_j'(s)|\leq c_{K_*}|\beta_j'(s)|\leq c_{K_*} A_* .
\]
Here we have used only $\beta_j(s)\in K_*$ and
$\beta_j'(s)\in E(\beta_j(s))$. At this point we do not know
whether $\alpha_j$ is horizontal. Take $0<s_0\leq s_1$ so small
that
\[
    \Psi_{s_0}(v_*)\ne v_* \quad\text{and}\quad
    c_{K_*} A_* s_0<\operatorname{dist}(x,\partial K),
\]
where $\operatorname{dist}$ denotes the round distance. By the
above estimate, the length of $\alpha_j$ on $[0,s_0]$ is at
most $c_{K_*} A_* s_0$. Since $\alpha_j(0)=x$, the curve cannot
reach the boundary of $K$ during this time.

Now both curves are contained in $U$. Applying
Lemma~\ref{lem:distribution}(ii) to the inverse map, we see that
$\alpha_j$ is horizontal on $[0,s_0]$. Hence $\alpha_j$ lies
in the same slice $S$ as its initial point. In particular,
$x_j=\alpha_j(s_0)$ belongs to $K\cap S$. Note that $K\cap S$
is compact since $K\subset Q$ and $S$ is given by fixing the
transverse coordinates. From \eqref{eq:slice} we get
$G_j(x_j)\to v_*$. On the other hand,
\[
              G_j(x_j)=\Psi_{s_0}(G_j(x))
                    \longrightarrow\Psi_{s_0}(v_*)\ne v_* .
\]
This contradiction proves the proposition.
\end{proof}

\section{Spherical means and the proof of the theorems}\label{sec:finish}

Let us now compute, under the assumptions of
Theorem~\ref{thm:growth}, the integral in \eqref{eq:separation}.
For this computation we need no assumption on the first moment
\eqref{eq:first}. We shall use the following harmonic function
of Ranjan and Shah. Set
\begin{equation}\label{eq:mu}
             \mu(r)=\frac{\int_0^r f(s)\dd s}{f(r)}\quad(r>0),
             \qquad \mu(0)=0 .
\end{equation}

\begin{lemma}[{\cite[p.~690]{RS02}, \cite[Theorem~9.1 and (9.2)]{KP13}}]
\label{lem:coordinate}
For each $q\in X$, define the $T_qX$-valued function $U_q$ by
\[
          U_q(x)=h\mu(r_q(x))\pi_q(x)\quad(x\ne q),\qquad U_q(q)=0.
\]
Then $U_q$ is harmonic and bounded. Moreover, $\lim_{r\to\infty}h\mu(r)=1$.
\end{lemma}
\begin{proof}
Near zero, write $f(r)=r^{n-1}F(r^2)$, where
$F$ is analytic and $F(0)=1$. From the equality
\[
              \frac{\mu(r)}r=
            \frac{\int_0^1 t^{n-1} F(r^2 t^2)\dd t}{F(r^2)}
\]
we see that $\mu(r)/r$ extends to an even analytic function at
zero. In normal coordinates $y$ at $q$ one has
$U_q(\exp_q y)=h(\mu(|y|)/|y|)y$. Since the coefficient is
analytic in $|y|^2$ near the origin, $U_q$ is smooth at $q$.
Differentiating \eqref{eq:mu}, we get $\mu'+m\mu=1$. Note that
$\pi_q$ is constant along each ray from $q$. Thus by
Lemma~\ref{lem:angular}, away from $q$ we have
\[
       \Delta U_q=h\bigl(\mu''+m\mu'+m'\mu\bigr)\pi_q
                       =h(\mu'+m\mu)'\pi_q=0 .
\]
By smoothness, the same vanishing holds at the center. Since
$m\geq h>0$, both the numerator and the denominator of
\eqref{eq:mu} tend to infinity as $r\to\infty$. The quotient
of their derivatives is $1/m(r)$, which tends to $1/h$.
By l'H\^opital's rule we obtain $\lim_{r\to\infty}\mu(r)=1/h$.
This also proves the boundedness of the function in the lemma.
\end{proof}

Knieper and Peyerimhoff proved the change of measure formula
\cite[Theorem~12.6]{KP13} for any noncompact simply connected
harmonic manifold. In their proof of \cite[(18.4)]{KP13}, they
also used the solution of the Dirichlet problem at infinity
given in \cite[Theorem~18.3]{KP13}. The latter theorem assumes
purely exponential volume growth. Here we obtain \eqref{eq:mean}
by first taking averages over geodesic spheres of finite radius.
See also the radiality result in \cite[Corollary~5.5]{BKP21}
and \cite[Proposition~6.2]{KP13}.

Let $u$ be a smooth harmonic function on $X$. By
\eqref{eq:polar} and the divergence theorem, for the spherical
mean about $p$ we have
\[
 \frac{d}{dr}\int_{S_pX} u(\gamma_v(r))\dd\sigma_p(v)
     =\frac{1}{\omega_{n-1}f(r)}
            \int_{B(p,r)}\Delta u\dd\vol_X=0.
\]
Hence the spherical mean is independent of $r$ and equals
$u(p)$ by letting $r\downarrow0$.

Fix $q\ne p$. Applying the above equality to each component of
$U_q$, we see that the mean of $U_q$ over any geodesic sphere
about $p$ is $U_q(p)$. Since $r_q(\gamma_v(r))\geq r-d(p,q)$
for all $v\in S_pX$, by \eqref{eq:uniform} and
Lemma~\ref{lem:coordinate} we have
$U_q(\gamma_v(r))\to F_{pq}(v)$ uniformly in $v$ as
$r\to\infty$. Taking the limit of the spherical means, we get
\begin{equation}\label{eq:mean}
       \int_{S_pX} F_{pq}(v)\dd\sigma_p(v)
                   =U_q(p)=h\mu(d(p,q))\pi_q(p).
\end{equation}
For any $g\in\Gamma$ with $gp\ne p$, set $q=g^{-1}p$.
Apply $d g_q$ to both sides of \eqref{eq:mean}. Since
$d g_q\,\pi_q(p)=\pi_p(gp)$ and $d(p,q)=d(p,gp)$, we have
\[
  \int_{S_pX}G_g(v)\dd\sigma_p(v)=h\mu(d(p,gp))\,\pi_p(gp).
\]
For any $v_*\in S_pX$, taking the inner product with $v_*$
and using the fact that $G_g(v)$ and $v_*$ are unit vectors,
we obtain
\begin{equation}\label{eq:concentration}
 \int_{S_pX}|G_g(v)-v_*|^2\dd\sigma_p(v)
    =2\bigl(1-h\mu(d(p,gp))\langle\pi_p(gp),v_*\rangle\bigr).
\end{equation}
Note that for each $g$ we have kept the center $q=g^{-1}p$
fixed in taking the limit as $r\to\infty$. Hence we need no
uniformity in \eqref{eq:uniform} with respect to the center.

\begin{proof}[Proof of Theorem~\ref{thm:growth}]
Since $m\geq h$, the function $e^{-hr}f(r)$ is nondecreasing
and has a positive lower bound for $r\geq1$. If the assertion
of the theorem were false, we would have $e^{-hr}f(r)\to\infty$
as $r\to\infty$. From \eqref{eq:moment} we would then get
$\int_1^\infty r a(r)\dd r=\infty$.

By Proposition~\ref{prop:regular}, take $p$ such that
$\U_p$ is nonempty. For this choice of $p$, applying
Proposition~\ref{prop:constraint} and Lemma~\ref{lem:distribution},
we obtain a nonempty open subset $U\subset\U_p$. Fix $v_*\in U$.
By Proposition~\ref{prop:nocollapse}, the infimum in
\eqref{eq:separation} is positive.

Let $D_0$ be the diameter of $M$. For any $x\in X$, take a
minimizing geodesic in $M$ joining the projection of $x$ to
that of $p$. Its lift starting at $x$ has length at most $D_0$
and ends at a point of $\Gamma p$. In particular, for any
positive integer $j$ there exists $g_j\in\Gamma$ such that
\[
                   d(g_jp,\gamma_{v_*}(j))\leq D_0 .
\]
By the triangle inequality, $r_p\geq j-D_0$ on the segment
from $\gamma_{v_*}(j)$ to $g_jp$. For $j>D_0+1$, integrating
the Hilbert--Schmidt norm $|d\pi_p|=\sqrt{a(r_p)}$ along this
segment gives
\[
       |\pi_p(g_jp)-v_*|\leq
               D_0\sup_{r\geq j-D_0}\sqrt{a(r)}\longrightarrow0.
\]
Hence $\langle\pi_p(g_jp),v_*\rangle\to1$. Since
$d(p,g_jp)\geq j-D_0\to\infty$, by Lemma~\ref{lem:coordinate}
we have $h\mu(d(p,g_jp))\to1$. It follows that the right-hand
side of \eqref{eq:concentration} tends to zero, which contradicts
\eqref{eq:separation}.

Thus $\int_1^\infty r a(r)\dd r$ is finite. Applying the
monotone convergence theorem to \eqref{eq:moment}, we get
\[
         \lim_{R\to\infty} f(R)e^{-hR}
          = f(1)e^{-h}\exp\left(\int_1^\infty(r-1)a(r)\dd r\right)
          \in (0,\infty).\qedhere
\]
\end{proof}

\begin{proof}[Proof of Theorem~\ref{thm:main}]
As observed above, we may assume that $n\geq2$. The universal
cover $X$ with the lifted metric is complete, simply connected
and harmonic. If $X$ is compact, the assertion concerning the
cover follows from Theorem~\ref{thm:szabo}. If $X$ is noncompact
and $h=0$, then by Theorem~\ref{thm:zero} we know that $X$ is
Euclidean.

Suppose now that $X$ is noncompact and $h>0$. By
Theorem~\ref{thm:growth}, $e^{-hr}f(r)$ has a finite positive
limit $L$ as $r\to\infty$. Since $e^{-hr}f(r)$ is nondecreasing
in $r$, we have
\[
        f(1)e^{-h}e^{hr}\leq f(r)\leq L e^{hr}\qquad(r\geq1).
\]
Hence $X$ has purely exponential volume growth in the sense of
\cite[Definition~2.2]{Kn12}. Since $M$ is a compact quotient of
$X$, by Theorem~\ref{thm:knieper} we see that $X$ is a symmetric
space of negative sectional curvature. In particular, there are
no flat two-planes and $X$ has rank one.

Finally, for any $p\in M$, take an evenly covered normal ball
$B$ about $p$. Lift $B$ to a ball $\widetilde B$ centered at
$\tilde p\in X$. The geodesic symmetry of $X$ at $\tilde p$
preserves $\widetilde B$ and hence induces the local geodesic
symmetry at $p$ by means of the covering isometry
$\widetilde B\to B$.
\end{proof}
\medskip
\noindent\textbf{Acknowledgments.}
Xueyuan Wan was supported by the National Key R\&D Program of China (Grant No.~2024YFA1013200) and the National Natural Science Foundation of China (Grant No.~12671100). The author used ChatGPT as an auxiliary tool in this work.
The author completed and verified all mathematical arguments and
takes full responsibility for the content of this paper.

\end{document}